\documentclass[a4,twoside, 10pt]{article}

\usepackage[a4paper,left=2.5cm,right=2.5cm,top=3.3cm,bottom=3.3cm, marginparwidth=2cm]{geometry}
\usepackage{amsmath,amssymb,amsthm,latexsym,enumitem,mathrsfs,mathtools,dsfont}
\usepackage{tikz,color}
\usepackage{tikz-cd}
\usepackage[colorlinks=true,citecolor=black,linkcolor=black,urlcolor=blue]{hyperref}
\usepackage[utf8]{inputenc}

\newcommand{\mytitle}{$G-$cellular motivic spaces }

\title{\mytitle}
\author{  
Joshua Ham,
Mircea Voineagu}
\date{}

\allowdisplaybreaks

\newtheorem{theorem}{Theorem}[section]
\newtheorem{lemma}[theorem]{Lemma}
\newtheorem{corollary}[theorem]{Corollary}
\newtheorem{proposition}[theorem]{Proposition}

\theoremstyle{definition}
\newtheorem{definition}[theorem]{Definition}
\newtheorem{example}[theorem]{Example}
\newtheorem{remark}[theorem]{Remark}

\DeclareMathOperator*{\hocolim}{hocolim}
\DeclareMathOperator*{\colim}{colim}

\DeclareMathOperator{\hocofib}{hocofib}

\DeclareMathOperator{\tor}{Tor}

\DeclareMathOperator{\Hom}{Hom}
\DeclareMathOperator{\map}{Map}

\DeclareMathOperator{\spec}{Spec}
\DeclareMathOperator{\proj}{Proj}

\DeclareMathOperator{\sym}{Sym}
\DeclareMathOperator{\cell}{Cell}
\DeclareMathOperator{\Th}{Th}
\DeclareMathOperator{\sk}{sk}
\DeclareMathOperator{\diag}{diag}

\DeclareMathOperator{\Span}{span}

\begin{document} 
  \maketitle
  \begin{abstract}
In this paper we study a notion of stably $G-$motivic cellularity for a finite abelian group $G$ over a field $k$ with $char(k)\nmid |G|$. We give examples of $G-$smooth schemes that are stably $G-$cellular and we show that the $G-$spectrum that defines  $G-$equivariant algebraic K-theory is a stably $G-$cellular spectrum for a finite abelian group $G$ over a field $k$ with $char(k)\nmid |G|$ and $k$ contains a $|G|^{th}$ primitive root of unity. In the end, we use $C_2-$cellularity and methods of Dugger-Isaksen to deduce K\"unneth theorems for a $C_2-$motivic ring spectrum and obtain new computations. 
   
\paragraph{Mathematics Subject Classification 2010.}
Primary:
    \href{https://mathscinet.ams.org/msc/msc2010.html?t=14Fxx&btn=Current}{14F42},
    \href{https://mathscinet.ams.org/msc/msc2010.html?t=55Pxx&btn=Current}{55P91}.
Secondary:
    \href{https://mathscinet.ams.org/msc/msc2010.html?t=55Pxx&btn=Current}{55P42},
    \href{https://mathscinet.ams.org/msc/msc2010.html?t=55Pxx&btn=Current}{55P92}.
    
\end{abstract} 

\tableofcontents
\section{Introduction}

In this paper we apply the model category theoretic cellularity methods of \cite{dugger} to the context of equivariant motivic homotopy as developed by \cite{hko2} and \cite{hvo2}. The use of cellularity in the motivic context is due to \cite{dugger}. After supplying the relevant definitions and some elementary properties of equivariant cellularity we give some examples, including the  $G-$equivariant Stiefel variety $V_n(V)$, for an actual $G-$representation $V$ and a finite abelian group $G$ such that $char(k)\nmid |G|$ and $k$ contains a $|G|^{th}$ primitive root of unity (this is Theorem \ref{stiefelcell}). Our enquiry leads to two main results. First, in section 2, we show that the $G-$equivariant motivic spectrum which represents $G-$equivariant algebraic $K$-theory is equivariantly cellular for a finite abelian group $G$ over a field $k$, $char(k)\nmid |G|$ and $k$ contains a $|G|^{th}$ primitive root of unity (this is Theorem \ref{kglc2iscell}). This follows from an examination of Grassmannian varieties where, using a technique developed by \cite{wendt}, we show that $G-$equivariant Grassmannians are equivariantly cellular for $G$ as above (this is Corollary \ref{grasscell}).  

In the third section, we discuss consequences of $C_2-$cellularity for K\"unneth theorems for $C_2-$motivic ring spectra; this gives our second main result. Another reason for the restriction to a $C_2-$action in this section, beside having Bredon motivic cohomology as main application, is that many of the tools we use in this section are proved in the context of $C_2-$actions. As with previous generalisations of cellular methods (e.g. motivic \cite{dugger}, stable \cite{ekmm} and equivariant \cite{lm} variants) our $C_2-$cellularity produces Eilenberg-Moore type spectral sequences and we produce such a spectral sequence in our $C_2-$equivariant motivic context in section 3.1, using similar methods. In section 3.2 we address our second main result which is the existence of K\"unneth spectral sequences in the $C_2-$equivariant motivic setting. The method of proof for the convergence of such sequences is adapted directly from \cite{dugger} and follows from the study of the Eilenberg-Moore type spectral sequence proved in section 3.1. Our setting is distinct by virtue of housing more elementary spheres. Consequently, the spectral sequences we produce are penta-graded. Applying these spectral sequences over the Bredon motivic cohomology spectrum gives K\"unneth theorems for Bredon motivic cohomology and in particular new computations for Bredon motivic cohomology.

  \subsection{Background and Notation}\label{backnot}
Let $G$ be a finite group over a perfect field $k$ with $char(k)\nmid |G|$. The equivariant motivic flasque model structure of \cite{hko2} is the localisation of the equivariant flasque model category of $G-$motivic spaces at the equivariant Nisnevich $cd$-structure and at the equivariant motivic weak equivalences. Stabilisation of a $G-$equivariant motivic model at the regular representation sphere $T^\rho$ was performed in \cite{hvo2}. While the latter stabilised a variant of the equivariant motivic model structure based on the equivariant closed flasque structure, rather than the equivariant flasque structure, we stabilise the model category of \cite{hko2}. These constructions are inspired by work in non-equivariant motivic homotopy theory. The flasque model structure on simplicial presheaves and the associated localisations were developed in \cite{isaksen}, and the theory of $cd$-structures is expounded in \cite{voevodsky10}. The symmetric monoidal stabilisation techniques are taken directly from \cite{hoveysass}.

The following are the notations we use in this paper:
\begin{itemize}
\item $k$ denotes a perfect field.
\item $C_2$ denotes the finite group scheme $\spec k\coprod\spec k$ over $k$ with standard group operation. Whenever we use this group scheme, we make the additional assumption that $char(k)\neq2$.
\item Unless specified otherwise, $G$ denotes a finite abelian scheme with cardinal $|G|$ coprime with char($k$). Sometimes, the group $G$ fulfils in addition the condition
\begin{equation} \label{gr}
\text{there is a primitive } |G|^{th} \text{ root of unity in the field } k.
\end{equation}
According to \cite[Lemma 5.2]{hvo1} when the finite abelian group $G$ with $char(k)\nmid |G|$ as above fulfills condition (\ref{gr}) any irreducible $G-$representation has dimension $1$. We also know that there are exactly $|G|$ non-isomorphic $1$-dimensional irreducible $G-$representations.
\item $Sch_k^{G}$ denotes the category of separable $G-$schemes of finite type over $k$, and $Sm^{G}_k$ denotes the subcategory of such $G-$schemes which are also smooth.
\item $Spc^{G}$, $Spc^{G}_\bullet$, and $Spt^{G}$ denote the categories of $G-$motivic spaces, pointed $G-$motivic spaces, and $G-$motivic symmetric spectra, respectively (see \cite{hvo2}).
\item When equipped with the (resp. stable) flasque motivic model structure, these categories yield the unstable, unstable pointed, and stable equivariant motivic homotopy categories. These are denoted $H^{G}$, $H^{G}_\bullet$, and $SH^{G}$, respectively.
\item We write $\wedge\dashv\underline{\Hom}$ for the symmetric closed monoidal functors in $Spc^{G}_\bullet$ and $Spt^{G}$. The derived and total derived functors are denoted by $\wedge^\mathbb{L}\dashv\mathbb{R}\underline{\Hom}$.
\item We write $\map$ (resp. $\widetilde{\map}$) for the (resp. homotopy) function complex bifunctors in $Spc^{G}_\bullet$ and $Spt^{G}$.
\item We write a $C_2-$representation over $k$ as $V=a+p\sigma$ where $1$ and $\sigma$ denote the trivial and sign representations, respectively. In particular, we treat the regular representation $\rho=k[C_2]$ as the representation $1+\sigma$.
\item $RO(G)$ denotes the Grothendieck group of isomorphism classes of virtual representations over $k$. Equipped with the induced tensor product, this is a ring.
\item For a $G-$representation $V$, the associated affine and projective spaces are given by
\begin{align*}
\mathbb{A}(V) &=\spec(\sym(V^\vee)), \\
\mathbb{P}(V) &=\proj(\sym(V^\vee)).
\end{align*}
\item The four elementary spheres in $Spc^{C_2}_\bullet$ are denoted as follows.
	\begin{itemize}
	\item The space represented by the simplicial set $\Delta^1/\partial\Delta^1$ is the trivial simplicial sphere $S^1$.
	\item The trivial Tate sphere $S^1_t$ is represented by the pointed scheme $(\mathbb{G}_m,1)$ with trivial action.
	\item The sign simplicial sphere $S^\sigma$ is given by the homotopy colimit
	\[
	C_{2+}\to S^0\to S^\sigma.
	\]
	\item The sign Tate sphere $S^\sigma_t$ is represented by the pointed scheme $(\mathbb{G}_m,1)$ with $C_2-$action given by $x\mapsto 1/x$.
	\end{itemize}
We employ the indexing convention
\[
S^{a+p\sigma,b+q\sigma}=(S^1)^{a-b}\wedge (S^\sigma)^{p-q}\wedge (S^1_t)^b\wedge (S^\sigma_t)^q.
\]
This is typically written $S^{V,W}$, where $V=a+p\sigma$ and $W=b+q\sigma$.

\item Fix the notation $T^0=S^0$. For a non-zero finite dimensional $G-$representation $V$, the algebraic representation sphere $T^V$ is obtained as the homotopy cofibre
\[
\mathbb{P}(V)\to \mathbb{P}(1\oplus V)\to T^V.
\]
We write $Sph_k$ for the collection of algebraic representation spheres $T^V$, indexed by non-virtual $G-$representations $V$. 


\item Every equivariant algebraic representation sphere $T^V$ is a factor of $T^{n\rho}$ for some $n$ (c.f. \cite[Lemma 3.4]{ktendo}) when $G$ is a finite abelian group with $char(k)\nmid |G|$. Consequently, stabilising with respect to $T^\rho$ ensures that there is a stable sphere $T^V$ for every virtual representation $V$. In the case of $C_2$, the decomposition $T^\rho\simeq S^{2+2\sigma,1+\sigma}$ (\cite{hko1} \S4.1) ensures the existence of stable spheres $S^{a+p\sigma,b+q\sigma}$ for every $a,b,p,q\in\mathbb{Z}$. These are often written as $S^{V,W}$ for $V,W\in RO(C_2)$.

\item The four elementary $C_2-$motivic spheres are cofibrant in the $C_2-$equivariant motivic model category. Indeed, they are flasque cofibrant because the Tate spheres $S^1_t$, $S^{\sigma}_t$ are representable, $S^1$ is a constant simplicial presheaf, and $S^\sigma$ is a homotopy cofibre of representables. We fix cofibrant models for the four stable inverse elementary spheres. Similarly, for every irreducible representation $V$, the sphere $T^V$ is cofibrant in the $G-$equivariant motivic model, and we fix cofibrant models for the stable inverse spheres. This ensures that all spheres are cofibrant. 

\item In cocomplete monoidal categories with a finitely presentable unit, strongly dualisable implies finitely presentable \cite[Lemma 8.6]{mccrudden02}. The unit $S^0$ of $Spt^G$ is the free suspension spectrum of a representable space, so it is finitely presentable. Since all stable spheres have monoidal inverses, they are also strongly dualisable \cite[Propositions 1.3, 1.4]{aelk}. Consequently, all stable spheres are finitely presentable.

\item For each pair $V,W\in RO(C_2)$, the $(V,W)$-indexed stable homotopy group of a $C_2-$motivic spectrum $X$ is defined by $\pi_{V,W}(X)=SH^{C_2}(S^{V,W},X)$. We write $X_\bullet$ for the $RO(C_2)^2$-graded abelian group $\bigoplus_{V,W\in RO(C_2)}\pi_{V,W}(X)$.
\item For a $C_2-$motivic ring spectrum $E$, the $E$-cohomology of a $C_2-$motivic spectrum $X$ is denoted by $E^{V,W}(X)=\pi_{-V,-W}(\underline{\Hom}(X,E))$. Again, the graded sum of these groups is denoted by $E^\bullet(X)$. In the case that $E$ represents Bredon motivic cohomology, we have $E^\bullet(X)=\widetilde{H}_{C_2}^{\star,\star}(X)$.
\end{itemize}

{\bf{Acknowledgements}} This article is adapted from parts of the first author's PhD thesis, completed at the University of New South Wales, Sydney under the supervision of the second author. The second author thanks Jeremiah Heller for useful comments on an earlier draft of this paper. Thanks go to the anonymous reviewer for keen-sighted advice and an improvement to Proposition \ref{celldciscell}.


\section{\texorpdfstring{$G-$} \text{cellular} motivic spaces}

Let $G$ a finite abelian group with $char(k)\nmid |G|$. In this section, we address the question of $G-$cellularity and $G-$linearity directly. First, we define classes of equivariantly cellular spectra, spaces, and so on, and provide some elementary examples. Next, we compare equivariant cellularity with equivariant affine stratifications, and apply this to the case of equivariant Grassmannians. From this follows our first main theorem, that $G-$equivariant algebraic $K$-theory is $G-$equivariantly cellular for $G$ that fulfills in addition condition (\ref{gr}). After presenting this theorem, we include a subsection on $G-$linearity and show that this also includes the $G-$equivariant Grassmannians. 

\subsection{\texorpdfstring{$G-$} \text{cellular} motivic spaces}

We recall the notion of cellularity developed in \cite{dugger}.

\begin{definition}[$\mathcal{A}$-cellular]
Let $\mathcal{M}$ be a pointed model category, and let $\mathcal{A}$ be a set of objects in $\mathcal{M}$. The class of $\mathcal{A}$-cellular objects is the smallest class of objects of $\mathcal{M}$ with the following properties.
\begin{enumerate}
\item every object of $\mathcal{A}$ is $\mathcal{A}$-cellular.
\item if $X$ is weakly equivalent in $\mathcal{M}$ to an $\mathcal{A}$-cellular object, then $X$ is $\mathcal{A}$-cellular.
\item if $D:I\to \mathcal{M}$ is a diagram such that each $D_i$ is $\mathcal{A}$-cellular, then so is $\hocolim D$.
\end{enumerate}
\end{definition}

Analogously to \textit{loc. cit.} we apply this notion to the equivariant motivic model categories.

\begin{definition}[$G-$Cellular]
Let $\mathcal{A}=\{S^{V,W}:V,W\in RO(C_2) \text{, } 0\leq W\leq V\}$ be the set of spheres in $Spc^{C_2}_\bullet$ equipped with the motivic (flasque unless otherwise stated) model structure, and let $\mathcal{B}=\{S^{V,W}:V,W\in RO(C_2)\}$ be the set of spheres in $Spt^{C_2}$ equipped with the induced stable model structure. For a finite abelian group $G$ (other than $C_2$) over a field $k$ with $char(k)\nmid |G|$ we denote $\mathcal{B}^G=\{T^V: V\in RO(G)\}$ in $Spt^G$.
\begin{itemize}
\item A $C_2-$motivic spectrum is $C_2-$cellular if it is $\mathcal{B}$-cellular; write $Spt^{C_2}_{cell}$ for the class of $C_2-$cellular spectra.
A $G-$motivic spectrum is $G-$cellular if it is $\mathcal{B}^G$-cellular; write $Spt^{G}_{cell}$ for the class of $G-$cellular spectra.
\item A pointed $C_2-$motivic space is unstably $C_2-$cellular if it is $\mathcal{A}$-cellular; write $Spc^{C_2}_{\bullet,cell}$ for the class of unstably $C_2-$cellular pointed spaces.
\item A pointed $G-$motivic space $X$ is stably $G-$cellular if $\Sigma^\infty X\in Spt^{G}_{cell}$; write $Spc^{G}_{\bullet,stabcell}$ for the class of stably $G-$cellular pointed spaces. We similarly define the class $Spc^{C_2}_{\bullet,stabcell}$ of stably $C_2-$cellular pointed spaces.
\item A pointed $G-$scheme (resp. $C_2-$scheme) is unstably or stably $G-$cellular (resp. $C_2-$cellular) if the pointed space it represents is.
\item An unpointed space or $G-$scheme (resp. $C_2-$scheme) $X$ is (un)stably $G-$cellular (resp. $C_2-$cellular) if $X_+$ is.
\end{itemize}
\end{definition}

\begin{definition}[$E$-$C_2-$cellular]
Let $E$ be a $C_2-$motivic ring spectrum and write $\mathcal{E}=\{S^{V,W}\wedge E:V,W\in RO(C_2)\}$ for the set of $E$-spheres in the induced model category of right $E$-modules $Spt^{C_2}_E$. A right $E$-module $X$ is $E$-$C_2-$cellular, written $X\in Spt^{C_2}_{E,cell}$, if it is $\mathcal{E}$-cellular. We use the same notation and language for cellularity in categories of left modules and modules over commutative ring spectra.
\end{definition}

\begin{definition}[Finite $C_2-$cell complexes]
The finite $C_2-$cell complexes are the smallest class of objects in $Spt^{C_2}$ with the following properties.
\begin{enumerate}
\item The class contains the set $\mathcal{B}=\{S^{V,W}$: $V,W\in RO(C_2)\}$ of stable spheres.
\item The class is closed under weak equivalence.
\item If $X\to Y\to Z$ is a homotopy cofibre sequence and two of the objects are in the class, then so is the third.
\end{enumerate}
A finite $G-$cell complex has the last two properties and  the property that the class contains the set $\mathcal{B}^G$ of stable spheres.

We write $X\in Spt^{C_2}_{fcell}$ if $X$ is a finitely cellular $C_2-$motivic spectrum. We call a pointed $C_2-$motivic space $X$ finitely stably $C_2-$cellular if $\Sigma^\infty X\in Spt^{C_2}_{fcell}$; we call a pointed $C_2-$scheme finitely stably $C_2-$cellular if the pointed space it represents is; we call an unpointed $C_2-$motivic space or $C_2-$scheme $X$ finitely stably cellular if $X_+$ is. We use the same conventions for $G$ other than $C_2$. 

If $E$ is a $C_2-$motivic ring spectrum, we write $Spt^{C_2}_{E,fcell}$ for the class of finite $E$-$C_2-$cell complexes in the induced model category right $E$-modules. These are defined as above, but with respect to the right $E$-spheres $S^{V,W}\wedge E$. We use the same notation and language for finite cellularity in categories of left modules and modules over commutative ring spectra. We define $Spt^G_{E,fcell}$ similarly (with respect to the $E\wedge T^V$ and $T^V\wedge E$ spheres).
\end{definition}

\begin{remark}
It follows from \cite[Lemma 2.5]{dugger} that there are inclusions of classes $Spt^G_{fcell}\subset Spt^G_{cell}$ and $Spt^G_{E,fcell}\subset Spt^G_{E,cell}$ for both cases of $G$.
\end{remark}

The following two propositions show that the classes of unstably $C_2$-cellular spaces and of $C_2$-cellular spectra are independent of model structure.

\begin{proposition}\label{cellmodindep}
Let $\mathcal{A}$ be a set of objects in a pointed category $\mathcal{C}$. Let $\mathcal{M}$ and $\mathcal{N}$ be two cofibrantly generated simplicial model structures on $\mathcal{C}$ with identical weak equivalences, and suppose that the identity functor is a left Quillen equivalence from $\mathcal{M}$ to $\mathcal{N}$. Then an object of $\mathcal{C}$ is $\mathcal{A}$-cellular with respect to $\mathcal{M}$ if and only if it is $\mathcal{A}$-cellular with respect to $\mathcal{N}$.
\end{proposition}

\begin{proof}
The identity functor obviously preserves $\mathcal{A}$; by assumption it preserves all weak equivalences. If $I$ is a small category, there is an induced Quillen equivalence $\mathcal{M}^I\to\mathcal{N}^I$ of diagram categories with projective model structures \cite[Theorems 11.6.5, 11.7.3]{hirschhorn}. Write $(Q_\mathcal{M},R_\mathcal{M})$ and $(Q_\mathcal{N},R_\mathcal{N})$ for the associated cofibrant and fibrant replacement functors on diagram model categories. Let $D:I\to\mathcal{C}$ be a diagram. We claim that $\colim Q_\mathcal{M}R_\mathcal{N}Q_\mathcal{N}D$ is weakly equivalent to both $\hocolim_\mathcal{M}D:=\colim Q_\mathcal{M}D$ and $\hocolim_\mathcal{N}D:=\colim Q_\mathcal{N}D$ (since the weak equivalences of $\mathcal{M}$ and $\mathcal{N}$ are identical, the term is unambiguous). Now $\colim$ preserves weak equivalences in the image of $Q_\mathcal{N}$ \cite[Lemma 2.2.6]{riehlhtpy}; since $r_\mathcal{N}:1\Rightarrow R_\mathcal{N}$ is a natural transformation via $\mathcal{N}^I$-acyclic cofibrations, $R_\mathcal{N}$ preserves this image; since $1:\mathcal{M}^I\to \mathcal{N}^I$ is left Quillen, $Q_\mathcal{M}$ preserves this image. Consequently, $\colim$ preserves the weak equivalence zig-zag
\[
Q_\mathcal{M}R_\mathcal{N}Q_\mathcal{N}D\to R_\mathcal{N}Q_\mathcal{N}D\leftarrow Q_\mathcal{N}D.
\]
Ergo, $\colim Q_\mathcal{M}R_\mathcal{N}Q_\mathcal{N}D\simeq \hocolim_\mathcal{N}D$. Next, $Q_\mathcal{M}$ is homotopical (as in \cite[Remark 2.2.2]{riehlhtpy}), so it preserves the weak equivalence zig-zag
\[
R_\mathcal{N}Q_\mathcal{N}D\leftarrow Q_\mathcal{N}D\to D,
\]
and $\colim$ preserves weak equivalences in the image of $Q_\mathcal{M}$, so $\colim Q_\mathcal{M}R_\mathcal{N}Q_\mathcal{N}D\simeq \colim Q_\mathcal{M}D=\hocolim_\mathcal{M}D$. We conclude that the class of $\mathcal{A}$-cellular objects is the same for $\mathcal{M}$ and $\mathcal{N}$.
\end{proof}

\begin{proposition}\label{stabcellmodindep}
The class of unstably $C_2-$cellular (resp. pointed) spaces in $Spc^{C_2}$ (resp. $Spc^{C_2}_\bullet$) is the same across the closed flasque, flasque, and injective motivic model structures. The same is true for the class of $C_2-$cellular spectra in $Spt^{C_2}$ across the stable model structures induced by these.
\end{proposition}

\begin{proof}
The first statement follows from Proposition \ref{cellmodindep}, \cite[Theorem 4.3]{hko2}, and \cite[Theorem A.4]{hvo2}. When working stably, \cite[Theorem 9.3]{hoveysass} tells us that the unstable Quillen equivalences induce stable ones. We write, by definition,  $F_m\dashv Ev_m$ for the adjunction where $Ev_m$ evaluates a $C_2-$motivic spectrum at the $m^\text{th}$ level $C_2-$motivic space. To apply Proposition \ref{cellmodindep}, we only need to check that the stable weak equivalences are identical. Write $clfl$, $fl$, and $inj$ for the motivic closed flasque, motivic flasque, and motivic injective model structures respectively. By \cite[Definition 8.6]{hoveysass}, for $i\in\{clfl, \text{ } fl, \text{ } inj\}$, the stable $i$-weak equivalences are the $S_i$-local equivalences, where
\[
S_i=\{F_{n+1}(QC\wedge T^\rho)\to F_nQC\}
\]
as $n$ ranges over the natural numbers, $C$ ranges over the domains and codomains of the generating $i$-cofibrations, and $Q$ denotes $i$-cofibrant approximation. We claim that every $S_i$-local equivalence is also an $S_j$-local equivalence. Suppose that $f$ is an $S_i$-local equivalence, $Z^j$ is $S_j$-local, and $Z^j\to Z^i$ is an $S_i$-local approximation. Writing $\widetilde{\map}_i(-,-)$ for the $i$-levelwise homotopy function complex, we have a zig-zag of derived functors and natural transformations
\[
\begin{tikzcd}
\widetilde{\map}_j(-,Z^j) & \widetilde{\map}_j(-,Z^i) \ar[l] \ar[r] & \widetilde{\map}_i(-,Z^i)
\end{tikzcd}
\]
in which the first arrow is a natural weak equivalence \cite[Theorem 17.6.3 (1)]{hirschhorn} and the second is a natural isomorphism \cite[Proposition 17.4.16 (1)]{hirschhorn}. Therefore, it suffices to show that every $S_j$-local object admits an $S_i$-local approximation \cite[Definition 3.1.4 (b)]{hirschhorn}. The stable right Quillen identity functors $inj\to fl\to clfl$ ensure that every $S_{inj}$-local object is $S_{fl}$-local is $S_{clfl}$-local, so one direction is clear. Fix an $S_{clfl}$-local object $Z$, and take a levelwise $i$-local approximation $Z\to Z^\prime$. It suffices to show that each adjoint structure map $Z^\prime_n\to \Omega^{2\rho,\rho}Z^\prime_{n+1}$ is an unstable weak equivalence \cite[Theorem 8.8]{hoveysass}. Consider the commutative diagram
\[
\begin{tikzcd}
Z_n \ar[d] \ar[r] & \Omega^{2\rho,\rho}Z_{n+1} \ar[d] \\
Z^\prime_n \ar[r] & \Omega^{2\rho,\rho}Z^\prime_{n+1}
\end{tikzcd}
\]
in which the left vertical and top horizontal maps are unstable weak equivalences. The motivic closed flasque model structure is monoidal \cite[Theorem A.4]{hvo2} and  $T^\rho$ is closed flasque cofibrant, so $\Omega^{2\rho,\rho}$ preserves weak equivalences between closed flasque fibrant objects. So the right vertical map is an unstable weak equivalence. Ergo, the bottom horizontal map is a weak equivalence and $Z^\prime$ is $S_i$-local.
\end{proof}

\begin{remark} Going forward, we use language of $G-$cellularity to equivocally refer to both definitions of cellularity: $G=C_2$ with all four elementary spheres and $G\neq C_2$ with only the algebraic representation spheres. Some results only apply to the former notion, in which case we will explicitly write `$C_2-$cellular'.
\end{remark}

\begin{example}\label{elementarycell}
Here we display some elementary $G-$cell complexes. Let $V$ be a non-zero $G-$representation.
\begin{enumerate}[label=\roman*.]
\item If $X$ is an unstably $G-$cellular pointed space, then it is also stably $G-$cellular. This is because, in the injective model structure, the left Quillen functor $\Sigma^\infty$ respects weak equivalences and homotopy colimits (c.f. \cite[Lemma 3.1]{dugger}).
\item If each $X_i$ is a $G-$cellular (unpointed) $G-$motivic space, so is $\coprod_{i\in I} X_i$ (c.f. \cite[Lemma 3.2]{dugger}).
\item If $X$ and $Y$ are unstably $G-$cellular pointed spaces, so too is $X\wedge Y$. If $X$ and $Y$ are stably $G-$cellular pointed spaces, so too are $X\times Y$ and $X\wedge Y$. These results follow from the preservation of weak equivalences and homotopy colimits by left Quillen product functors in the injective model structure (c.f. \cite[Lemmata 3.3, 3.4]{dugger}).
\item The point is the homotopy cofibre
\[
S^0\to S^0\to \ast,
\]
so it is a finite $G-$cell complex. More generally, the affine space $\mathbb{A}(V)$ is finitely $G-$cellular, since it is equivariantly $\mathbb{A}^1$-homotopy equivalent to the point. Here we used $T^0=S^0$.
\item The homotopy cofibre sequence
\[
C_{2+}\to S^0\to S^\sigma
\]
in $Spc^{C_2}_\bullet$ shows that $C_2$ is a finitely stably $C_2-$cellular (unpointed) $C_2-$scheme. 
\item If a pointed scheme $X$ is stably cellular in the sense of \cite{dugger}, then $X$ is stably $C_2-$cellular (with trivial $C_2-$action) from \cite[Theorem A.11]{hvo2}. Moreover, if a pointed $C_2-$scheme $X$ has $X^e$ stably cellular in the sense of \cite{dugger}, then  $C_{2+}\wedge X$ is also stably $C_2-$cellular from \cite[Lemma A.9]{hvo2}.
\item In view of the homotopy cofibre sequence in $Spc^{G}_\bullet$
\[
\mathbb{A}(V)-0_+\to \mathbb{A}(V)_+\to T^V,
\]
affine space with the origin missing is also a finitely stably $G-$cellular (unpointed) $G-$scheme.
\item Let $V$ a $G-$representation with $G$ in addition satisfying property $(\ref{gr})$. Fix a decomposition of $V$ into irreducible $1$-dimensional representations $V=\bigoplus_{i=1}^s a_ir_i$ with $s=|G|$ and consider the projective space $\mathbb{P}(V)$. Induction and the cofibre sequence
\[
\mathbb{P}(V)\to \mathbb{P}(1\oplus V)\to T^V
\]
allow us to assume that $a_1=0$ or $a_1=1$. For each $i$, the non-equivariant isomorphism of vector spaces $V\to V\otimes r_i^{-1}$ gives an equivariant isomorphism of $G-$varieties $\mathbb{P}(V)\to \mathbb{P}(V\otimes r_i^{-1})$. Using the same cofibre sequence and induction, we may suppose $a_i=0$ or $a_i=1$. Repeating this process for each index $i$, we reduce to the case $V=1$. But $\mathbb{P}(1)=\ast$ is finitely $G-$cellular by example iv. It follows that $\mathbb{P}(V)$ is finitely $G-$cellular. 

Notice that the argument works for any $G-$representation $V$ that is a sum of irreducible $1$-representations, with $G$ a finite group with $char(k)\nmid |G|$.
\item The spaces $EC_2:=\displaystyle{\colim_{n\to\infty}}( \mathbb{A}(n\sigma)-0)$ and $\widetilde{EC_2}:=\hocofib(EC_{2+}\to S^0)$ are stably (not finitely) $C_2-$cellular. 
\end{enumerate}
\end{example}

For a more substantial example, we consider the equivariant Stiefel variety $V_n(V)$ of $n$-frames in a $G-$representation $V$, with group action induced by the action on $V$ and $G$ a finite abelian group with $char(k)\nmid |G|$ and satisfying condition (\ref{gr}). We use Dugger-Isaksen's method of utilising completely stably cellular covers to show that the equivariant Stiefel varieties are stably $G-$cellular.

\begin{definition}[Completely stably $G-$cellular]
A finite equivariant Zariski cover $\{U_i\to X\}_{i=1}^n$ in $Sm^G_k$ is called completely stably $G-$cellular if every intersection $U_{i_1}\times_X U_{i_2}\times_X\cdots\times_X U_{i_m}$ is stably $G-$cellular.
\end{definition}

\begin{proposition}\label{completecellcover}				
Let $G$ finite group with $char(k)\nmid|G|$. If a smooth $G-$scheme $X$ has a finite equivariant Zariski cover which is completely stably $G-$cellular, then $X$ is stably $G-$cellular.
\end{proposition}

\begin{proof}
Let $f=\coprod_i f_{i\in I}:\coprod_{i\in I} U_i\to X$ be a completely stably $G-$cellular finite equivariant Zariski cover and consider the \u Cech complex $\check{C}(f)$
\[
\cdots\to \coprod_{i\neq j}U_i\times_XU_j\to \coprod_{i\in I} U_i
\]
treated as a $G-$motivic space (c.f. \cite{voevodsky10} \S5). The \u Cech morphism $\eta(f): \check{C}(f)\to X$ of $G-$motivic spaces is totally determined by $f$. It follows from the assumption that the simplicial smooth $G-$scheme $\check{C}(f)$ is a stably $G-$cellular $G-$motivic space. But $\eta(f)$ is an equivariant motivic weak equivalence from \cite[Theorem 6.2]{dhi} and from the fact that equivariant Nisnevich cd-structure fulfills the conditions of \cite[Corrolary 5.10, Proposition 3.8]{voevodsky10}. Therefore, $X$ is stably $G-$cellular. 
\end{proof}

\begin{theorem}\label{stiefelcell}						
Let $G$ be a finite abelian group with $char(k)\nmid|G|$ satisfying condition (\ref{gr}). For any representation $V$ and $1\leq n\leq \dim V$, the equivariant Stiefel variety $V_n(V)$ is stably $G-$cellular.
\end{theorem}

\begin{proof}
We argue by induction on $n$: in the base case, $V_1(V)=\mathbb{A}(V)-0$ is stably $G-$cellular for any $V$ (Example \ref{elementarycell} vii). Suppose for induction that $V_{n-1}(V)$ is stably $G-$cellular for every representation $V$. Now fix $V$ which, by our assumptions and \cite[Lemma 5.2]{hvo1}, is a direct sum of one-dimensional representations: let $B$ denote an ordered basis for $V$ with respect to this decomposition. Consider the equivariant map $p:V_n(V)\to \mathbb{A}(V)-0$ that picks out the first vector in an ordered set of $n$ linearly independent vectors. For $i\in B$, let $U_i$ be the open invariant set of $\mathbb{A}(V)-0$ consisting of all vectors $\textbf{x}$ such that $\textbf{x}_i\neq0$ . If $J\subseteq B$, we may compute
\[
U_J=\bigcap_{j\in J} U_j\cong (\prod_{j\in J} \mathbb{A}(\Span j)-0) \times \mathbb{A}(V-\Span J)
\]
where $\mathbb{A}(V-\Span J)$ is the closed invariant subset of $\mathbb{A}(V)$ with zeroes in coordinates indexed by $J$. Write $\alpha$ for both the coordinate index $\min J$ and the one-dimensional subrepresentation $\Span\min J$ of $V$ determined by that index; let $V-\alpha$ be the complementary subrepresentation. We write $(-)_\beta$ to denote the $\beta$-indexed component: in particular, $(-)_\alpha$ denotes the $\min J$-indexed component. We define the trivialisation over $U_J$ by
\[
\begin{tikzcd}
U_J\times V_{n-1}(V-\alpha)\times\mathbb{A}(n-1) \ar[dr] \ar[rr,"h_J"]
&& p^{-1}U_J\ar[dl] \\
& U_J \\
(\textbf{x},\textbf{v}^j,t_j)_{j=1}^{n-1} \ar[ddd,dotted] \ar[rr,mapsto] \ar[dr,mapsto]
&& (\textbf{x},t_j\textbf{x}+\textbf{v}^j)_{j=1}^{n-1} \ar[dd,dotted] \ar[dl,mapsto] \\
& \textbf{x} \ar[ddd,dotted] \\
&& (g\textbf{x},g(t_j\textbf{x}+\textbf{v}^j))_{j=1}^{n-1} \ar[d,"="] \\
(g\textbf{x},g\textbf{v}^j,t_j)_{j=1}^{n-1} \ar[rr,mapsto] \ar[dr,mapsto]
&& (g\textbf{x},t_jg\textbf{x}+g\textbf{v}^j)_{j=1}^{n-1} \ar[dl,mapsto] \\
& g\textbf{x}
\end{tikzcd}
\]
where the dotted arrows denote $G-$action, and the bottom right vertical arrow is the equality coming from the distributivity of matrix multiplication over addition and the centrality of scalars in $GL_{\dim V}$. Given $(\textbf{x},\textbf{v}^j,t_j)_{j=1}^{n-1}\in U_J\times V_{n-1}(V-\alpha)\times\mathbb{A}(n-1)$, we claim that the image $(\textbf{x},t_j\textbf{x}+\textbf{v}^j)_{j=1}^{n-1}$ is a frame in $V_n(V)$. If $\sum_j\lambda_j(t_j\textbf{x}+\textbf{v}^j)+\lambda_n\textbf{x}=0$, then $\sum_j\lambda_j t_j \textbf{x}_\alpha +\lambda_n\textbf{x}_\alpha=0$ and $\lambda_n=-\sum_j\lambda_jt_j$. This gives $\sum_j \lambda_j\textbf{v}^j=0$. It follows that each $\lambda_j=0$, so the image is a frame. As equivariance is displayed in the diagram above, we have a well-defined map in $Sm^G_k$. We will show that $h_J$ is an equivariant isomorphism. For surjectivity, fix $(\textbf{x},\textbf{w}^j)_{j=1}^{n-1}\in p^{-1}(U_J)$; in particular, $\textbf{x}_\alpha\neq0$. We let
\begin{align*}
t_j &=\frac{\textbf{w}^j_\alpha}{\textbf{x}_\alpha}, \\
\textbf{v}^j &=\textbf{w}^j-t_j\textbf{x}
\end{align*}
so that $\textbf{v}^j_\alpha=0$ and $\textbf{w}^j=t_j\textbf{x}+\textbf{v}^j$. If $\Sigma_j \lambda_j\textbf{v}^j=0$, setting $\lambda_n=-\Sigma_j\lambda_jt_j$ gives
\begin{align*}
\Sigma_j \lambda_j\textbf{w}^j+\lambda_n\textbf{x}
&= \Sigma_j \lambda_j\textbf{w}^j-(\Sigma_j\lambda_jt_j)\textbf{x} \\
&= \Sigma_j \lambda_j(\textbf{w}^j-t_j\textbf{x}) \\
&= \Sigma_j \lambda_j\textbf{v}^j \\
&=0.
\end{align*}
The linear independence of $(\textbf{x},\textbf{w}^j)_{j=1}^{n-1}$ ensures that $(\textbf{v}^j)_{j=1}^{n-1}\in V_{n-1}(V-\alpha)$ and we have surjectivity. For injectivity, suppose that $(\textbf{x},\textbf{v}^j,t_j)$ and $(\textbf{x}^\prime,\textbf{v}^{j\prime},t_j^\prime)$ both map to $(\textbf{x},\textbf{w}^j)$. Clearly $\textbf{x}=\textbf{x}^\prime$ and, for each $j$, $(t_j-t_j^\prime)\textbf{x}+(\textbf{v}^j-\textbf{v}^{j\prime})= 0$. Since $\textbf{x}_\alpha\neq0$ and both $\textbf{v}^j_\alpha,\textbf{v}^{j\prime}_\alpha=0$, it follows that $t_j=t_j^\prime$ and $\textbf{v}^j=\textbf{v}^{j\prime}$. So $h_J$ is an equivariant isomorphism. By induction and closure under products (Example \ref{elementarycell} iii), $p^{-1}(U_J)$ is stably $G-$cellular. Setting $V_i=p^{-1}(U_i)$ gives a completely stably $G-$cellular cover of $V_n(V)$. Applying Proposition \ref{completecellcover}, we conclude that $V_n(V)$ is stably $G-$cellular.
\end{proof}

In the case where the underlying field is either the real or complex numbers, the authors of \cite{hvo2} developed topological realisation Quillen functors. Let us consider how the classes of cellular objects behave under these functors.

\begin{remark}\label{realisationrem}
Suppose that the base field is the complex or the real numbers. According to \cite[Theorems A.14, A.17]{hvo2}, there are derived left Quillen topological realisation functors $Re_\mathbb{C}:SH_{C_2}(\mathbb{C})\to SH^{top}_{C_2}$ and $Re_{\mathbb{C},C_2}:SH_{C_2}(\mathbb{R})\to SH^{top}_{C_2\times C_2}$ from $C_2-$motivic spectra to $G-$topological spectra in which (\cite{bmcf} \S2 and \cite[Lemma 7.2]{hvo2})
\begin{align*}
Re_\mathbb{C}(S^{a+p\sigma,b+q\sigma})
&\simeq S^{a+p\sigma} & \text{and} \\
Re_{\mathbb{C},C_2}(S^{a+p\sigma,b+q\sigma})
&\simeq S^{(a-b)+(p-q)\sigma+b\epsilon+q\sigma\otimes\epsilon}.
\end{align*}
Since these topological realisation functors are derived left Quillen, they preserve weak equivalences and homotopy colimits. Consequently, complex and real realisation take $Spt^{C_2}_{cell}(\mathbb{C})$ and $Spt^{C_2}_{cell}(\mathbb{R})$ to $C_2-$CW and $(C_2\times C_2)$-CW spectra (in equivariant analogue with \cite{farjoun} Ch. 2 {\S}D.2.3), respectively. Since $C_{2}$ is stably $C_2-$cellular and we have closure under smash products, the sets 
\begin{align*}
\mathcal{S}_1 &=\{C_{2+}\wedge S^a, \text{ } S^a:a\in\mathbb{Z}\} \\
\mathcal{S}_2 &=\{C_{2+}\wedge S^a, \text{ } S^a:a\in\mathbb{Z}\}
\end{align*}
are contained in $Spt^{C_2}_{cell}(\mathbb{C})$ and $Spt^{C_2}_{cell}(\mathbb{R})$, respectively. As topological realisation is symmetric monoidal \cite[Theorems A.14, A.17]{hvo2}, we have
\begin{align*}
Re_\mathbb{C}(\mathcal{S}_1)
&= \{C_{2+}\wedge S^a,S^a:a\in\mathbb{Z}\} & \text{and} \\
Re_{\mathbb{C},C_2}(\mathcal{S}_2)
&= \{C_{2+}\wedge S^a,S^a:a\in\mathbb{Z}\}
\end{align*}
which generate all $C_2-$CW and partially $(C_2\times C_2)$-CW spectra, respectively. In this way, we produce a theory of $C_2-$cellular motivic spectra (over $\mathbb{C}$) that surjects onto the homotopy category of $C_2-$CW spectra. By $C_2-$CW approximation \cite[XII Theorem 7.11]{ehct}, these classes span the entire classical stable $C_2-$equivariant homotopy category.
\end{remark}

Our first main goal is to show the equivariant cellularity of equivariant Grassmannians. The following definition reproduces the familiar geometric method for describing the `cells' of Grassmannians.

\begin{definition}[Equivariant Grassmannian]
Let $G$ be a finite abelian group with $char(k)\nmid |G|$ and satisfying condition (\ref{gr}), let $V$ be a $G-$representation, and let $0\leq d \leq\dim(V)$. The equivariant Grassmannian $Gr_d(V)$ is the variety $Gr_d(\dim(V))$ of $d-$planes in $V$ with $G-$action induced by the linear action of $G$ on $V$.
\end{definition}

\begin{definition}[Equivariant stratification]\label{stratdef}
Let $X$ be a $G-$scheme and $\{S_i\}_{i\in I}$ a finite collection of pairwise disjoint invariant irreducible locally closed subschemes of $X$. We call $\{S_i\}_{i\in I}$ a stratification of $X$ with open strata $S_i$ if the following properties are satisfied.
\begin{enumerate}
\item The $G-$scheme $X=\coprod_{i\in I} S_i$ is a disjoint union of its open strata $S_i$.
\item For every $i\in I$, the closure $\overline{S_i}=\coprod_{j\in J_i} S_j$ (where $J_i\subseteq I$) is a union of open strata.
\end{enumerate}
If, for every $i\in I$, $S_i\cong\mathbb{A}(W_i)$ is an affine space associated to some representation $W_i$ and, for every $j\in J_i\setminus\{i\}$, $\dim W_j<\dim W_i$, we call the collection $\{S_i\}_{i\in I}$ an equivariant affine stratification.
\end{definition}

\begin{remark}\label{stratrem}
Any equivariant affine stratification $X=\coprod_j S_j$ produces a finite sequence of invariant closed subschemes $X_i=\bigcup_{\dim S_j\leq i} \overline{S_j}$, which may be arranged as
\[
\varnothing=X_{-1}\subset X_0\subset\cdots\subset X_{n-1}\subset X_n=X,
\]
where $\dim(X)=n$ and in which each complement
\begin{align*}
X_i\setminus X_{i-1}
&\cong \left(\bigcup_{\dim S_j\leq i} \overline{S_j}\right)
		\setminus\left(\bigcup_{\dim S_j\leq i-1} \overline{S_j}\right) \\
&\cong \coprod_{\dim S_j=i} S_j
\end{align*}
is equivariantly isomorphic to a finite disjoint union of $i$-dimensional affine spaces $\mathbb{A}(W_j)$.
\end{remark}

\begin{remark}
The authors of \cite[pp. 616-7]{dugger} and \cite[Remark 2.12 (2)]{ms23} comment that affine stratifications do not easily give cellularity results. This is because it is not clear that each step in a skeletal filtration (as displayed in Remark \ref{stratrem}) is attached through a homotopy colimit of cells. For this reason, when addressing the cellularity of Grassmannians, the authors of \cite{dugger} take a fibre bundle approach. Since equivariant fibre bundles are less convenient than their non-equivariant cousins, we seek to overcome the barrier between stratification and cellularity. Matthias Wendt \cite[Proposition 2.2]{wendt} realised that, after stabilisation, the skeletal filtration of Remark \ref{stratrem} allows for a downward induction: lower dimensional cells are attached to higher dimensional ones via the shifted Thom spaces of their normal bundles. This approach was later refined by \cite{voelkel}, who considered objects after finitely many suspensions. Below, we follow Wendt's methodology to show this is also true $G-$equivariantly. That is, the stabilisation of the $(n-i)^\text{th}$ downward step of an equivariant affine stratification with $n$ steps is obtained via the homotopy purity sequence
\[ 
X\setminus X_i \to X\setminus X_{i-1}\to \Th(N_i).
\]
This approach shifts the problem to an investigation of Thom spaces of normal bundles. As a result, we obtain $G-$cellularity for equivariant Grassmannians (Corollary \ref{grasscell}).
\end{remark}

\begin{proposition}\label{celldciscell}
Let $X$ be a smooth $C_2-$scheme over $k$. Assume that there is a filtration of $X$ by invariant closed subschemes
\[
\varnothing=X_{-1}\subset X_0\subset\cdots\subset X_{n-1}\subset X_n=X.
\]
Also assume that, for each $i$, there is a smooth $C_2-$scheme $Z_i$, and an equivariant algebraic vector bundle $\phi_i:X_i\setminus X_{i-1}\to Z_i$. Then $X$ is stably $\mathcal{A}$-cellular for
\[
\mathcal{A}=\{S^j\wedge \Th(N_i): j\in\mathbb{Z}, \text{ } 0\leq i<n\}\cup\{Z_n\},
\]
where $\Th(N_i)$ is defined via the homotopy cofibre sequence
\[
X\setminus X_i\to X\setminus X_{i-1}\to \Th(N_i).
\]
\end{proposition}

\begin{proof}
Since each $Z_i$ is smooth, and each $\phi_i$ is locally a projection from affine space, each $X_i\setminus X_{i-1}$ is smooth. Ergo, each disjoint union $X\setminus X_i=\coprod_{j>i} X_j\setminus X_{j-1}$ is smooth. Thus, for each $i$, we have a closed embedding $X_i\setminus X_{i-1}\to X\setminus X_{i-1}$ in $Sm^{C_2}_k$. Applying equivariant homotopy purity \cite[Theorem 7.6]{hko2} gives a cofibre sequence
\[
S^{-1}\wedge \Th(N_i)\to X\setminus X_i\to X\setminus X_{i-1}
\]
in $H^{C_2}_\bullet$. Now $X\setminus X_{n-1}\simeq Z_n$ and $S^{-1}\wedge\Th(N_i)$ (for $0\leq i<n$) are $\mathcal{A}$-cellular by definition. By applying \cite[Lemma 2.2]{dugger}, downward induction starting from $i=n-1$ implies that $X\setminus X_{i-1}$ is $\mathcal{A}$-cellular for any $0\leq i\leq n$. In particular $X=X\setminus X_{-1}$ is $\mathcal{A}$-cellular.
\end{proof}

\begin{remark} \label{add} In Proposition \ref{celldciscell} we can consider $G-$schemes with $G$ tame group scheme as in \cite[Definition 2.26]{hoyois} (in particular for $G$ finite group with char$(k)$ doesn't divide $|G|$) and 
\[
\mathcal{A}=\{S^j\wedge \Th(N_i): j\in\mathbb{Z}, \text{ } 0\leq i<n\}\cup\{Z_n\},
\]
and we obtain the same conclusion because of \cite[Theorem 3.23]{hoyois}.
\end{remark}

To apply Proposition \ref{celldciscell}, we will need an explicit computation of the Thom spaces of normal bundles of Schubert cells. The following lemma will help us with that.

\begin{lemma}\label{tavisav}
Let $G$ be a finite abelian group with $char(k)\nmid |G|$ and satisfying condition (\ref{gr}). The tangent bundle over the affine space $\mathbb{A}(V)$ is equivariantly isomorphic to 
$\mathbb{A}(V\oplus V)$.
\end{lemma}

\begin{proof}
For clarity, we treat $\mathbb{A}(V)$ as a pair $(\mathbb{A}^n,g)$ where $\mathbb{A}^n=\spec k[T_1,\ldots,T_n]$ is the standard non-equivariant affine $n$-space and $g$ is the automorphism of $\mathbb{A}^n$ given by $T_i\mapsto a_i T_i$ (as determined by $V$ for some $a_i\in k^\times$ not necessary distinct). For $x\in\mathbb{A}(V)$, we have a non-equivariant identification of the tangent space $\mathbb{A}^n\cong T_x\mathbb{A}^n$, given on closed points by $v=(v_i)\mapsto \left(\overline{f}\mapsto \sum v_i\frac{\partial f}{\partial T_i}(x)\right)$. Under this identification, the morphism of tangent spaces $dg_x:\mathbb{A}^n\to \mathbb{A}^n$ induced by $g$ is given by the Jacobian of $g$. But $g=\diag(a_1T_1,\ldots,a_jT_j,a_{j+1}T_{j+1},\ldots,a_nT_n)$ has Jacobian $\diag(a_1,\ldots,a_n)$, so $dg_x$ is identical to the natural $G-$action of $\mathbb{A}(V)$. Consequently, $G$ acts on the non-equivariant global trivialisation $T\mathbb{A}^n\cong\mathbb{A}^{n+n}$ diagonally by $g$.  This gives an equivariant global trivialisation $T\mathbb{A}(V)\cong \mathbb{A}(V\oplus V)$.
\end{proof}

\begin{proposition}\label{nicestratcell}
Let $G$ be a finite abelian group with $char(k)\nmid |G|$ and satisfying condition (\ref{gr}). Let $X\in Sm^{G}_k$ have an equivariant affine stratification $X=\coprod_{i\in I}S_i$ (see Definition \ref{stratdef}). Suppose that each $S_i\cong\mathbb{A}(W_i)$ is closed in an open invariant neighbourhood $U_i\cong\mathbb{A}(V_i)$ where the embedding $S_i\to U_i$ is induced by an immersion of representations $W_i\to V_i$. Then $X$ is stably $G-$cellular.
\end{proposition}

\begin{proof}
We use the standard filtration
\[
\varnothing=X_{-1}\subset X_0\subset\cdots\subset X_{n-1}\subset X_n=X
\]
induced by dimension $X_i=\bigcup_{\dim S_j\leq i}\overline{S_j}$. From Proposition \ref{celldciscell} (and Remark \ref{add}), it suffices to construct equivariant algebraic vector bundles $\phi_i:X_i\setminus X_{i-1}\to Z_i$ such that each $Z_i$ is smooth, each $\Th(N_i)$ is stably $G-$cellular, and $Z_n$ is stably $G-$cellular.  We define $Z_i=X_i\setminus X_{i-1}$ and $\phi_i=1$. By definition $X_i\setminus X_{i-1}=\coprod_{\dim S_j=i}S_j$ is a finite disjoint union of $i$-dimensional strata with $\dim(\overline{S_j}\setminus S_j)<\dim S_j$. It follows that, if $\dim S_j=i$, $\overline{S_j}\cap Z_i= S_j$. Because there are finitely many strata, each $i$-dimensional stratum is a connected component of $Z_i$. As each $S_j\cong\mathbb{A}(W_j)$ is smooth, $Z_i$ is smooth. We also note that $Z_n$ is stably $G-$cellular (Example \ref{elementarycell} ii and iv). It remains to show that, for each smooth closed pair $(X\setminus X_{i-1},X_i\setminus X_{i-1})$, the Thom space $\Th(N_i)$ is stably $G-$cellular. Since each $i$-dimensional stratum $S_j$ gives a connected component $f^j:S_j\to Z_i$, the normal sheaf of $Z_i$ decomposes as a direct sum
\[
N_{Z_i|X\setminus X_{i-1}}\cong \bigoplus_{\dim S_j=i}f^j_\ast N_{S_j|X\setminus X_{i-1}}.
\]
Therefore, we may restrict to a single stratum $S_j$. 
Since $S_j$ is closed in $U_j$, it follows that
\[
N_{S_j|X\setminus X_{i-1}}\cong N_{S_j|(X\setminus X_{i-1})\cap U_j} \cong N_{S_j|U_j},
\]
so we compute the normal bundle of the smooth closed pair $(U_j,S_j)$. Applying Lemma \ref{tavisav}, $TS_j\cong S_j\times\mathbb{A}(W_j)$ and $TU_j\cong U_j\times\mathbb{A}(V_j)$. The assumption that $S_j\to U_j$ is an immersion of representations $W_j\to V_j$ ensures that the normal bundle $NS_j$ is the quotient
\[
S_j\times\mathbb{A}(W_j)\to S_j\times\mathbb{A}(V_j)
\to S_j\times\mathbb{A}(V_j-W_j).
\]
It follows that $\Th(N_i)\simeq\bigvee_{\dim S_j=i}T^{V_j-W_j}$ is stably $G-$cellular. We are done.
\end{proof}

\begin{corollary}\label{grasscell}
Let $G$ be a finite abelian group with $char(k)\nmid |G|$ and satisfying condition (\ref{gr}), and let $V$ be a $G-$representation. The equivariant Grassmannian $Gr_d(V)$ is stably $G-$cellular.
\end{corollary}

\begin{proof}
Consider the equivariant affine stratification of the Grassmannian by Schubert cells $\Omega^\circ_J$. Associated to each cell are an equivariant Schubert variety $\Omega_J=\overline{\Omega_J^\circ}$ and an invariant open affine chart $U_J\cong\mathbb{A}(V_J)$. Because $V$ can be written as a direct sum of irreducible one-representations this is similar to and follows from the same methods as in \cite{af23} (see p. 131). In particular, $\Omega_J\cap U_J=\Omega^\circ_J\simeq \mathbb{A}(W_J)$ and the embedding $\Omega^\circ_J\to U_J$ is induced by an inclusion of representations $W_J\to V_J$. The result follows from Proposition \ref{nicestratcell}. 
\end{proof}

Now that Grassmannian varieties have been attended to, it remains to extend this to equivariant algebraic $K$-theory. 

\begin{corollary}\label{indcell}
The infinite Grassmannian $Gr:=\colim_n Gr_n(\rho^{2n})$, as a filtered colimit of stably $G-$cellular spaces, is stably $G-$cellular.
\end{corollary}

\begin{remark}
In any non-trivial case, the definition $Gr:=\colim_n Gr_n(\rho^n)$ will suffice. We use the above definition to ensure that when $G$ is the trivial group, we obtain the non-equivariant infinite Grassmannian rather than the degenerate Grassmannian $\colim_nGr_n(1^n)=\ast$.
\end{remark}

\begin{definition}\label{unstablektheory}
According to \cite[Theorem 1]{ktendo}, equivariant algebraic $K$-theory is unstably representable: if $X$ is a smooth $G-$scheme, there are isomorphisms
\[
K_n(G,X)\cong [X_+\wedge S^n,\mathbb{Z}\times Gr]_{H_\bullet^{G}}.
\]
For a pointed $G-$scheme $(X,x)$, we write $i:x\to X$ for the inclusion. Then
\[
K_n(G,(X,x)):=\ker\left([X_+\wedge S^n,\mathbb{Z}\times Gr]_{H_\bullet^G}\xrightarrow{K_n(G,i)} [x_+\wedge S^n,\mathbb{Z}\times Gr]_{H_\bullet^G}\right)
\]
denotes the subgroup of $K_n(G,X)$ that vanishes on $x$. Similarly, for pointed $G-$schemes $(X,x)$ and $(Y,y)$, $K_n(G,(X,x)\wedge(Y,y))$ denotes the subgroup of $K_n(G,X\times Y)$ that vanishes on $(X\times \{y\})\cup(\{x\}\times Y)$, and is computed as
\[
\ker\left([(X\times Y)_+\wedge S^n,\mathbb{Z}\times Gr]_{H_\bullet^G}\to [((X\times \{y\})\cup(\{x\}\times Y))_+\wedge S^n,\mathbb{Z}\times Gr]_{H_\bullet^G}\right).
\]
It follows immediately from \cite[Theorem 1]{ktendo} that there are isomorphisms
\[
K_n(G,(X,x)\wedge(Y,y))\cong [((X,x)\wedge(Y,y))_+\wedge S^n,\mathbb{Z}\times Gr]_{H_\bullet^{G}}.
\]
We will often suppress basepoints in notation.
\end{definition}

\begin{remark}\label{ektperiod}
Let $G$ be a finite group with $char(k)\nmid |G|$ satisfying condition (\ref{gr}) and write $1=r_1,r_2,\ldots, r_{s}$ for the irreducible (one-dimensional) representations of $G$ over $k$, $s=|G|$. Let $(X,x)$ be a pointed smooth $G-$scheme. Applying the projective bundle theorem for equivariant algebraic $K$-theory \cite[Theorem 3.1]{thoma1}, we have 
\begin{align*}
K_n\left(G, X\times\prod_{i=1}^s \mathbb{P}(1\oplus r_i)\right)
&\cong K_n\left(G,X\times\prod_{i=2}^s\mathbb{P}(1\oplus r_i)\right)^2 \\ &\vdots \\
&\cong K_n(G, X\times \mathbb{P}(1\oplus r_{s}))^{(2^{s-1})} \\
&\cong K_n(G,X)^{(2^{s})}.
\end{align*}
For each $i$, fix a basepoint $y_i\in\mathbb{P}(1\oplus r_i)$ and, for each $j$, denote the basepoint of $\bigwedge_{i=j}^s (\mathbb{P}(1\oplus r_i),y_i)$ by $\wedge_j y_i$. We have the induced isomorphisms
\begin{align*}
K_n\left(G, (X,x)\wedge\left(\bigwedge_{i=1}^s\mathbb{P}(1\oplus r_i),\wedge_1y_i \right)\right)
&\cong K_n\left(G,(X,x)\wedge\left(\bigwedge_{i=2}^s\mathbb{P}(1\oplus r_i),\wedge_2y_i\right)\right) \\
&\vdots \\
&\cong K_n(G,(X,x)\wedge(\mathbb{P}(1\oplus r_{s}),y_s)) \\
&\cong K_n(G,(X,x)).
\end{align*}
Given the identification
\begin{align*}
T^\rho
&\cong T^1\wedge T^{r_2}\wedge\cdots\wedge T^{r_{s}} \\
&\cong \mathbb{P}^1\wedge\mathbb{P}(1\oplus r_2)\wedge\cdots\wedge\mathbb{P}(1\oplus r_{s}),
\end{align*}
we have
\begin{align*}
[X,\mathbb{Z}\times Gr]_{H_\bullet^G}
&\cong [T^\rho\wedge X,\mathbb{Z}\times Gr]_{H_\bullet^G}.
\end{align*}
From \cite[Lemmata 4.2, 6.1]{ktendo}, we have an isomorphism
\[
[\colim_{i\in \mathbb{N}}[-i,i]\times Gr_i(\rho^{2i}),\mathbb{Z}\times Gr]_{H_\bullet^G}
\cong \lim_{i\in \mathbb{N}}[[-i,i]\times Gr_i(\rho^{2i}),\mathbb{Z}\times Gr]_{H_\bullet^G}.
\]
Putting these together, we have an isomorphism of equivariant $K_0$ groups:
\begin{align*}
[\mathbb{Z}\times Gr,\mathbb{Z}\times Gr]_{H_\bullet^G}
&\cong \lim_{i\in \mathbb{N}}[[-i,i]\times Gr_i(\rho^{2i}),\mathbb{Z}\times Gr]_{H_\bullet^G} \\
&\cong \lim_{i\in \mathbb{N}}[T^\rho\wedge([-i,i]\times Gr_i(\rho^{2i})),\mathbb{Z}\times Gr]_{H_\bullet^G} \\
&\cong [T^\rho\wedge(\mathbb{Z}\times Gr),\mathbb{Z}\times Gr]_{H_\bullet^G}.
\end{align*}

\end{remark}

\begin{definition}[$G-$Equivariant $K$-theory spectrum]\label{ktheoryspectrum}
We let $Ex$ denote equivariant motivic fibrant replacement. Combining the properties above, we define the $G-$equivariant $K$-theory spectrum
\[
KGL_G:= (Ex(\mathbb{Z}\times Gr), T^\rho\wedge Ex(\mathbb{Z}\times Gr)\to Ex(\mathbb{Z}\times Gr)),
\]
with bonding maps given by the map associated to the identity under the isomorphism of Remark \ref{ektperiod}.
\end{definition}

\begin{remark}
The construction we supply for $G-$equivariant algebraic $K$-theory is a slight alteration of that in \cite{ktendo}. This is because, being modelled by a $T^\rho$-spectrum, it is a $RO(G)$-graded cohomology theory (not just a $\mathbb{Z}$-graded one).
\end{remark}

\begin{lemma}\label{spectrumascolim}						
Let $E=\{E_n,T^\rho\wedge E_n\to E_{n+1}\}$ be a $G-$motivic spectrum. Then $E$ is weakly equivalent to the homotopy colimit of the diagram
\[
\Sigma^\infty E_0\to T^{-\rho}\wedge\Sigma^\infty E_1\to T^{-2\rho}\wedge\Sigma^\infty E_2\to \cdots.
\]
In particular, a $G-$motivic spectrum is $G-$cellular if each level is stably $G-$cellular.
\end{lemma}

\begin{proof}
One model for $T^{-n\rho}\wedge\Sigma^\infty E_n$ is given by the formula
\[
(T^{-n\rho}\wedge\Sigma^\infty E_n)_k=
\begin{cases}
T^{(k-n)\rho}\wedge E_n & k\geq n \\
E_k & \text{otherwise}.
\end{cases}
\]
Thus, for every $k$, $(T^{-n\rho}\wedge\Sigma^\infty E_n)_k=E_k$ for sufficiently large $n$. Since homotopy colimits of spectra are computed degreewise in $k$, this shows that the homotopy colimit has $k^\text{th}$ term equal to $E_k$, as desired.
\end{proof}

\begin{theorem}\label{kglc2iscell}										
Let $G$ be a finite abelian group with $char(k)\nmid |G|$ and satisfying condition (\ref{gr}). Then the  $G-$equivariant algebraic $K$-theory spectrum $KGL_G$ is $G-$cellular.
\end{theorem}

\begin{proof}
For the equivariant algebraic $K$-theory spectrum to be $G-$cellular, it suffices (by Lemma \ref{spectrumascolim}) to show that $\mathbb{Z}\times Gr\cong \colim_{i\in\mathbb{N}}[-i,i]\times Gr_i(\rho^{2i})$ is stably $G-$cellular. As filtered colimits in $Spc^G_\bullet$ are homotopy colimits, we may consider $[-i,i]\times Gr_i(\rho^{2i})$. This is a coproduct of stably $G-$cellular schemes (Corollary \ref{grasscell}), therefore it is stably $G-$cellular (Example \ref{elementarycell} ii). 
\end{proof}

\subsection{\texorpdfstring{$G-$} \text{linear} spaces}

We now consider classes of equivariantly linear objects. Once again, our primary examples are the equivariant Grassmannian varieties. For simplicity we restrict to the case $G=C_2$ (but see Remark \ref{genG}).
\begin{definition}  Let $V$ be a $C_2-$representation and $E\rightarrow X$ a $C_2-$equivariant vector
bundle. Say that $E$ is type $V$ if every point $x\in X$ is contained in an invariant open
neighborhood $U\subset X$ such that $E_{|U}$ is isomorphic, as a $C_2-$equivariant vector
bundle, to the product bundle $U\times\mathbb{A}(V)\rightarrow U$.
\end{definition}
\begin{definition}[$C_2-$linear spectra]\label{c2lindef}
The class $Spt^{C_2}_{lin}$ of $C_2-$linear ($C_2-$motivic) spectra is defined to be the smallest class in $Spt^{C_2}$ with the following properties.
\begin{enumerate}
\item The class contains the spheres $S^{V,W}$ with $V,W\in RO(C_2)$.
\item The class is closed under weak equivalence.
\item If $X\to Y\to Z$ is a homotopy cofibre sequence and two of the objects are in the class, then so is the third.
\item Let $\xi \colon E\to X$ be an equivariant algebraic vector bundle of type $V$, for some representation $V$, over a smooth $C_2-$scheme $X$. Then $\Sigma^\infty\Th\xi$ belongs to the class if and only if $\Sigma^\infty X_+$ belongs to the class.
\end{enumerate}
A pointed $C_2-$motivic space $X$ is $C_2-$linear if $\Sigma^\infty X$ is; an unpointed $C_2-$motivic space $X$ is $C_2-$linear if $X_+$ is; a (resp. pointed) $C_2-$scheme is $C_2-$linear if the (resp. pointed) $C_2-$motivic space it represents is.
\end{definition}

\begin{definition}[Quasi-$C_2-$linear]\label{qlindef}
We define quasi-$C_2-$linearity by an inductive process. A smooth $C_2-$scheme is $0$-$C_2-$linear if it is empty or equivariantly isomorphic to a disjoint union of affine spaces $\mathbb{A}(V_i)$, for some representations $V_i$. Let $n$ be a positive integer. A smooth $C_2-$scheme $Y$ is $n$-$C_2-$linear if there exists a triple $(Z,X,U)$ of smooth $C_2-$schemes of the following form.
\begin{enumerate}
\item $Z\subseteq X$ is an equivariant closed immersion with open complement $U$.
\item The normal bundle $N_{Z|X}$ of $Z$ is of type $V$ for some representation $V$.
\item There are integers $n_1,n_2<n$ such that $Z$ is $n_1$-$C_2-$linear and either $X$ or $U$ is $n_2$-$C_2-$linear.
\item $Y$ is equivariantly isomorphic to the third object of the triple.
\end{enumerate}
A smooth $C_2-$scheme is quasi-$C_2-$linear if it is $n$-$C_2-$linear for some $n\geq0$.
\end{definition}

\begin{proposition}\label{qlinislin}
For any quasi-$C_2-$linear scheme $X$ in $Sm^{C_2}_k$, the $C_2-$motivic spectrum $\Sigma^\infty X_+$ is $C_2-$linear.
\end{proposition}

\begin{proof} 
Firstly, the $0$-linear objects $\mathbb{A}(V)$ are $C_2-$linear. Let $Y$ be $n$-$C_2-$linear and suppose that, for all $m<n$, all $m$-$C_2-$linear schemes are $C_2-$linear. There is a triple $(Z,X,U)$ where $Z\subseteq X$ is an equivariant closed immersion with open complement $U$ and normal bundle $N_{Z|X}$ of type $V$, for some representation $V$. Moreover, $Z$ and one of $X$ and $U$ are $m$-$C_2-$linear for some $m<n$ (i.e. they are $C_2-$linear) and $Y$ is equivariantly isomorphic to the third. By equivariant homotopy purity, we have the homotopy cofibre sequence
\[
U\to X\to \Th(N_{Z|X}).
\]
Since $Z$ is $C_2-$linear and $N_{Z|X}$ is of type $V$, $\Th(N_{Z|X})$ is $C_2-$linear. It follows that $Y$ is $C_2-$linear by two-out-of-three \cite[Lemma 2.5]{dugger}. The result follows by induction.
\end{proof}

\begin{proposition}\label{nicestratqlin}
Let $X\in Sm^{C_2}_k$ and suppose that $X$ has an equivariant affine stratification $X=\coprod_{i\in I}S_i$ (c.f. Definition \ref{stratdef}). Suppose that each $S_i\cong\mathbb{A}(W_i)$ is closed in an open invariant neighbourhood $U_i\cong\mathbb{A}(V_i)$ where the embedding $S_i\to U_i$ is induced by an immersion of representations $W_i\to V_i$. Then $X$ is quasi-$C_2-$linear.  Hence, it is $C_2-$linear.
\end{proposition}

\begin{proof}
This argument is a modification of Proposition \ref{celldciscell} and Proposition \ref{nicestratcell}. As usual, we set $X_i=\bigcup_{\dim S_j\leq i}\overline{S_j}$ to obtain a filtration
\[
\varnothing=X_{-1}\subset X_0\subset\cdots\subset X_{n-1}\subset X_n=X
\] 
in which $X_i\setminus X_{i-1}\to X\setminus X_{i-1}$ is a closed equivariant immersion in $Sm^{C_2}_k$ for every $i$. In the triple $(Z_i,Y_i,O_i)=(X_i\setminus X_{i-1},X\setminus X_{i-1}, X\setminus X_i)$, the closed part $\coprod_{\dim S_j=i}S_j$ is $0$-$C_2-$linear. Moreover, as $Z_i$ is a finite union of $C_2-$invariant pairwise disjoint open strata, each $i$-dimensional stratum is an invariant connected component $f^j \colon S_j\to Z_i$. Thus, the normal bundle $N_{Z_i|Y_i}\cong \bigoplus_j f^j_\ast N_{S_j|Y_i}$ is a direct sum of the normal bundles of strata. We write $U_j\setminus X_{i-1}$ for $U_j\cap (X\setminus X_{i-1})$. Since $S_j$ is closed in both $X\setminus X_{i-1}$ and $U_j$, we have
\[
N|_{S_j|X\setminus X_{i-1}}\cong N|_{S_j|U_j\setminus X_{i-1}}\cong N|_{S_j|U_j}.
\]
Now, Lemma \ref{tavisav} and our assumption on the embedding $S_j\to U_j$ ensure that $TS_j\cong S_j\times\mathbb{A}(W_j)$ and $TU_j|_{S_j}\cong S_j\times\mathbb{A}(V_j)$ so that $N_{S_j|X\setminus X_{i-1}}\cong S_j\times\mathbb{A}(V_i-W_i)$. In particular, $N_{Z_i|Y_i}$ is of type $\bigoplus_j(V_j-W_j)$, so our triple satisfies the quasi-$C_2-$linearity axioms. It follows that $X\setminus X_{i-1}$ is $(m+1)$-$C_2-$linear if $X\setminus X_i$ is $m$-$C_2-$linear. Since $X\setminus X_{-1}=X$ it suffices, by induction, to observe that the base case $X\setminus X_{n-1}\cong \coprod_{\dim S_j=n} S_j$ is $0$-$C_2-$linear. So $X$ is quasi-$C_2-$linear; the second statement follows from Proposition \ref{qlinislin}.
\end{proof}

\begin{corollary}\label{grasslin}
Let $V=a+p\sigma$ and $d\leq n=a+p$. The equivariant Grassmannian $Gr_d(V)$ is $C_2-$linear.
\end{corollary}

\begin{proof}
The usual stratification of a Grassmannian by Schubert cells satisfies the desired conditions as in Corollary \ref{grasscell}. The result follows from Proposition \ref{nicestratqlin} and Proposition \ref{qlinislin}. 
\end{proof}

\begin{remark} \label{genG}
Similarly to the previous section, the results can be generalized to a finite abelian group $G$ with $char(k)\nmid |G|$ and satisfying condition (\ref{gr}) using (\cite[Theorem 3.23]{hoyois}).
\end{remark}

\section{K\"unneth spectral sequences for a \texorpdfstring{$C_2-$} \text{motivic} ring spectrum}

In this section, we turn to our second main result: the existence of convergent K\"unneth spectral sequences for a $C_2-$motivic ring spectrum. As above, our methodology follows \cite[Theorem 8.6]{dugger}, which is a homotopical variant of \cite[Theorem 4.5]{joshua01}. The standard format for cellularity-based Eilenberg-Moore arguments is due to \cite{ekmm}. Two extended arguments that apply the Eilenberg-Moore sequence at modules over ring spectra detail cases in which a K\"unneth spectral sequence converges. The first argument shows convergence when one factor is finitely $C_2-$cellular, the second shows convergence when one factor is $C_2-$linear. Throughout this section, $E$ denotes a fibrant-cofibrant $C_2-$motivic ring spectrum.

\subsection{Eilenberg-Moore spectral sequence}

We will adapt \cite{ekmm} Ch. IV.5 to obtain an equivariant motivic Eillenberg-Moore spectral sequence. First, some comments on stable homotopy groups and the category $SH^G$.

\begin{remark}\label{htpyfcl}
As all stable spheres are finitely presentable (c.f. \S\ref{backnot}), homotopy groups commute with filtered colimits in $SH^{C_2}$. In particular, they take mapping telescopes in $Spt^{C_2}$ to filtered colimits in the category of $RO(C_2)^2$-graded abelian groups.
\end{remark}

\begin{proposition}\label{picontract}
If $X\in Spt^{C_2}_{E,cell}$ and $\pi_{V,W}X=0$ for all $V,W\in RO(C_2)$, then $X$ is contractible.
\end{proposition}

\begin{proof}
Let $RX$ be a fibrant replacement for $X$ and let $\mathcal{A}$ be the class of all $E$-modules $A$ such that the pointed homotopy function complex of $E$-modules $\widetilde{\map}_E(A,X)$ is contractible in $s\textbf{SET}_\bullet$. Since $\widetilde{\map}_E(-,X)\simeq \widetilde{\map}_E(-,RX)$ \cite[Theorem 17.6.3 (1)]{hirschhorn} is derived left Quillen \cite[Lemma 4.2.4]{hovey}, $\mathcal{A}$ is closed under weak equivalences and homotopy colimits. The homotopy mapping complexes output by $\widetilde{\map}_E$ are Kan complexes \cite[Proposition 17.1.6]{hirschhorn}. Ergo, we may check contractibility on homotopy groups:
\begin{align*}
\pi_n\widetilde{\map}_E(S^{V,W}\wedge E,X)
&\cong \pi_n\widetilde{\map}_E(S^{V,W}\wedge E,RX) & \text{\cite[Theorem 17.6.3 (1)]{hirschhorn}} \\
&\cong \pi_n\widetilde{\map}(S^{V,W},RX) & (\textit{loc. cit. } \text{Proposition } 17.4.16) \\
&\cong [S^n,\widetilde{\map}(S^{V,W},RX)]_{Ho(s\textbf{SET}_\bullet)} \\
&\cong [S^n\wedge S^{V,W},RX]_{SH^{C_2}} \\ 
&\cong \pi_{V+n,W}X \\
&=0.
\end{align*}
We deduce that $\mathcal{A}$ contains every $E$-$C_2-$cellular object. In particular, $SH^{C_2}_E(X,X)=0$ and the identity map of $X$ is null in $SH^{C_2}_E$. Thus $X$ is contractible as an $E$-module; the embedding $Spt^{C_2}_E\to Spt^{C_2}$ preserves weak equivalences, so $X$ is contractible as a $C_2-$motivic spectrum.
\end{proof}

\begin{corollary}\label{pidetectswe}
An $E$-module map between $E$-$C_2-$cellular spectra $X\to Y$ is a weak equivalence if it induces isomorphisms on $\pi_{V,W}$ for all $V,W\in RO(C_2)$.
\end{corollary}

\begin{proof}
Let $Z$ be the homotopy cofibre of $X\to Y$. Since $SH^{C_2}$ is a triangulated category, it is enough to prove that $Z$ is contractible \cite[Lemma 1.13.4.9]{stacks}. Our assumptions imply that $Z$ is $E$-$C_2-$cellular, and that $Z_\bullet=0$. So Proposition \ref{picontract} implies that $Z$ is indeed contractible.
\end{proof}

\begin{proposition}\label{shcompgen}
Let $G$ be a finite abelian group with $|G|$ coprime to $char(k)$. The smallest localising subcategory of $SH^G$ containing the set
\[
\mathcal{G}=\{T^{-1}\wedge^\mathbb{L}\Sigma^\infty X_+: T\in \text{Sph}_k, \text{ } X\in Sm^G_k \}
\]
is all of $SH^G$.
\end{proposition}

\begin{proof}
Let $\mathcal{T}$ be a localising subcategory of $SH^G$ containing $\mathcal{G}$. We must show that $\mathcal{T}$ is all of $SH^G$. If
\[
X_0\to X_1\to X_2\to\cdots
\]
is a countable directed sequence, we can model the homotopy colimit as the mapping telescope; this gives a homotopy cofibre sequence of the form
\[
\bigvee X_i\to \bigvee X_i\to \hocolim_i X_i\to \bigvee \Sigma X_i,
\]
where $\Sigma$ is the triangulated category suspension induced from the levelwise simplicial tensor by $S^1=S^{1,0}$. Similarly, below in this proof, we will use $\Sigma^k$ for $S^{k,0}\wedge-$. So, $\mathcal{T}$ is closed under countable directed homotopy colimits. Using Lemma \ref{spectrumascolim} and this fact, we are reduced to showing that $\mathcal{T}$ contains all objects $T^{-1}\wedge^\mathbb{L}\Sigma^\infty F$, where $F\in Spc^G_\bullet$ is a cofibrant $G-$motivic space and $T\in\text{Sph}_k$. We also notice that it is enough to consider only the spheres $T^{n\rho}$ for any $n\in \mathbb{Z}$.

If $F\in Spc^G_\bullet$ then, by \cite[Proposition 2.8]{duggeruht}, $F$ is weakly equivalent to a pointed simplicial presheaf $Q$ in which every level consists of a coproduct of representables together with a disjoint basepoint. Consider the skeletal filtration
\[
\ast=\sk_{-1}Q\hookrightarrow \sk_0Q\hookrightarrow \sk_1Q\hookrightarrow \cdots,
\]
the colimit (and thus homotopy colimit) of which is $Q$, and the cofibres of which have the form $\sk_kQ/\sk_{k-1}Q=\bigvee_\alpha \Sigma^k(X_\alpha)_+$, where $\{X_\alpha\}$ is some collection of smooth $G-$schemes. Applying the composite derived left Quillen functor $T^{-1}\wedge^\mathbb{L}\Sigma^\infty-$ gives a directed sequence of $G-$spectra whose homotopy colimit is weakly equivalent to $T^{-1}\wedge^\mathbb{L}\Sigma^\infty F$. Each homotopy cofibre has the form $\bigvee_\alpha\Sigma^k(T^{-1}\wedge^\mathbb{L}\Sigma^\infty (X_\alpha)_+)$, and therefore belongs to $\mathcal{T}$ (since $\mathcal{T}$ is localising). By induction, $T^{-1}\wedge^\mathbb{L}\Sigma^\infty(\sk_kQ)$ belongs to $\mathcal{T}$, for each $k\geq-1$. Because $\mathcal{T}$ is closed under countable directed homotopy colimits, it follows that $T^{-1}\wedge^\mathbb{L}\Sigma^\infty F\in\mathcal{T}$.
\end{proof}

\begin{theorem}[Eilenberg-Moore]\label{htpyss}
Let $M$ be a right $E$-$C_2-$cellular module, and $N$ a left $E$-module. Then there is a strongly convergent penta-graded spectral sequence of the form
\[
E^2_{\alpha,(V,W)}
=\tor^{E_\bullet}_{\alpha,(V,W)}(M_\bullet,N_\bullet)
\Rightarrow (M\wedge^\mathbb{L}_EN)_{\alpha+V,W}.
\]
\end{theorem}

\begin{proof}
If $P$ is a $RO(C_2)^{\oplus2}$-graded $E_\bullet$-module, we write $\Sigma^{V,W}P$ for the graded module with $(\Sigma^{V,W}P)_{(V^\prime,W^\prime)}=P_{(V^\prime-V,W^\prime-W)}$. Since the smash product is derived, we may assume $N$ is cofibrant. Choose a free resolution of $M_\bullet$ over $E_\bullet$:
\[
\cdots\to F_\alpha\xrightarrow{d_\alpha} F_{\alpha-1}\to\cdots\to F_0\xrightarrow{\epsilon} M_\bullet\to 0.
\]
We seek to lift this resolution into the category of $E$-modules. Let $Q_0=\ker\epsilon$ and $Q_\alpha=\ker d_\alpha$ for $\alpha\geq1$, so that $d_\alpha$ defines an epimorphism $F_\alpha\to Q_{\alpha-1}$. For $\alpha\geq0$, let $K_\alpha$ be the wedge of one copy of $S^{\alpha+V,W}\wedge^\mathbb{L}E$ for each basis element of $F_\alpha$ of degree $(V,W)$ and let $M_0=M$. Note that, since the spheres and $E$ are cofibrant, the $\mathbb{L}$ is superfluous in the construction of $K_\alpha$; also $(K_\alpha)_\bullet\cong\Sigma^{\alpha,0}F_\alpha$. Proceeding inductively from $M_0=M$, we construct homotopy cofibre sequences of right $E$-modules
\[
K_\alpha\xrightarrow{k_\alpha} M_\alpha\xrightarrow{i_\alpha} M_{\alpha+1}\xrightarrow{j_{\alpha+1}} \Sigma^{1,0} K_\alpha
\]
for $\alpha\geq0$, where $k_0$ is chosen to realise $\epsilon$ on homotopy groups and $k_\alpha$ is chosen to continue this realisation process. Specifically, the relationship between this homotopical construction and the resolution of $M_\bullet$ above is described by the following properties:
\begin{enumerate}[label=(\roman*)]
\item $k_0$ realises $\epsilon$ on homotopy groups.
\item $(M_\alpha)_\bullet=\Sigma^{\alpha,0} Q_{\alpha-1}$ for $\alpha\geq1$.
\item $k_\alpha$ realises $\Sigma^{\alpha,0} d_\alpha \colon \Sigma^{\alpha,0}F_\alpha\to \Sigma^{\alpha,0}Q_{\alpha-1}$ on homotopy groups for $\alpha\geq1$.
\item $i_\alpha$ induces the zero homomorphism on homotopy groups for $\alpha\geq0$.
\item $j_{\alpha+1}$ realises the inclusion $\Sigma^{\alpha+1,0}Q_\alpha\to \Sigma^{\alpha+1,0}F_\alpha$ on homotopy groups for $\alpha\geq0$.
\end{enumerate}
Observe that the $\alpha$ case of (iii) implies the $\alpha+1$ case of (ii), (iv) and (v); these in turn ensure that the $\alpha+1$ case of (iii) is well-defined. For each fixed $V,W\in RO(C_2)$, define
\begin{align*}
D^1_{\alpha,(V,W)}
&= (M_{\alpha+1}\wedge^\mathbb{L}_E N)_{\alpha+1+V,W} \quad \text{and} \\
E^1_{\alpha,(V,W)}
&= (K_\alpha\wedge^\mathbb{L}_E N)_{\alpha+V,W}.
\end{align*}
The cofibre sequences constructed above give maps
\begin{align*}
i &\equiv (i_\alpha)_\bullet \colon D^1_{\alpha-1,(1+V,W)}\to D^1_{\alpha,(V,W)} \\
j &\equiv (j_{\alpha+1})_\bullet \colon D^1_{\alpha,(V,W)}\to E^1_{\alpha,(V,W)} \\
k &\equiv (k_\alpha)_\bullet \colon E^1_{\alpha,(V,W)}\to D^1_{\alpha-1,(V,W)}.
\end{align*}
These display an exact couple in standard homological form. Since $K_\alpha$ is a wedge of various suspensions of $E$, indexed by a set of free generators for $F_\alpha$ as an $E_\bullet$-module, $K_\alpha\wedge_E N$ is a wedge of suspensions of $N$ indexed by the same set. Taking homotopy groups,
\begin{align*}
E^1_{\alpha,(V,W)}
&\cong  (K_\alpha\wedge^\mathbb{L}_E N)_{\alpha+V,W} \\
&\cong (K_\alpha\wedge_E N)_{\alpha+V,W} \\
&\cong (F_\alpha\otimes_{E_\bullet} N_\bullet)_{V,W}
\end{align*}
and $d_1$ agrees under this isomorphism with $d\otimes1$. Therefore,
\[
E^2_{\alpha,(V,W)}=\tor^{E_\bullet}_{\alpha,(V,W)}(M_\bullet,N_\bullet).
\]
Let $M_\infty$ denote the telescope $\hocolim M_\alpha$; since $M$ is $E$-$C_2-$cellular, so is each $M_\alpha$ and so is $M_\infty$. From Remark \ref{htpyfcl}, we have $(M_\infty)_\bullet\cong\colim_\alpha (M_\alpha)_\bullet$. By condition (iv) above, $\{(M_\alpha)_\bullet\}_\alpha$ is a filtered diagram in the category of tetra-graded abelian groups in which each map is zero. Therefore, the colimit $(M_\infty)_\bullet$ is zero. As $-\wedge^\mathbb{L}_EN$ commutes with homotopy colimits and weak equivalences,
\begin{align*}
\lim_\to(M_\alpha\wedge^\mathbb{L}_EN)_\bullet
&\cong \left(\hocolim (M_\alpha\wedge^\mathbb{L}_EN)\right)_\bullet & (\text{Remark } \ref{htpyfcl}) \\
&\cong (M_\infty\wedge^\mathbb{L}_EN)_\bullet \\
&\cong(\ast\wedge^\mathbb{L}_EN)_\bullet & (\text{Proposition } \ref{picontract}) \\
&=0.
\end{align*}
Lastly, \cite[Theorem 6.1 (b)]{boardman} ensures that the spectral sequence converges to
\[
\lim_\leftarrow(M_\alpha\wedge^\mathbb{L}_EN)_\bullet=(M\wedge^\mathbb{L}_EN)_\bullet.
\]
\end{proof}

\begin{remark}
We call our Eilenberg-Moore type spectral sequences `penta-graded' in the following sense. For each choice of $(p,b,q)\in\mathbb{Z}^3$, we have a spectral sequence with second page $E^2_{\alpha,(a+p\sigma,b+q\sigma)}$ indexed by the pair $(\alpha,a)\in\mathbb{Z}^2$. Collecting all such choices of $(p,b,q)$ yields the so-called penta-grading.
\end{remark}

\subsection{K\"unneth theorems for a \texorpdfstring{$C_2-$} \text{motivic} ring spectrum}
Let $A$ denote a $C_2-$motivic spectrum. The $E$-cohomology of $A$ is computed as
\[
E^{V,W}(A):=\pi_{-V,-W}\mathbb{R}\underline{\Hom}(A,E).
\]
In particular, the $E$-cohomology of a $C_2-$scheme $X$ is
\[
E^{\star,\star}(X)=\mathbb{R}\underline{\Hom}(\Sigma^\infty X_+,E)_{-\star,-\star}.
\]
Consequently, the K\"unneth spectral sequence for $E$ at $C_2-$motivic spectra $A$ and $B$ is obtained from the Eilenberg-Moore spectral sequence by substituting $M=\mathbb{R}\underline{\Hom}(A,E)$ and $N=\mathbb{R}\underline{\Hom}(B,E)$. The following argument shows that if, say, $B$ is finitely $C_2-$cellular, the sequence thus obtained converges to $E^{\star,\star}(A\wedge^\mathbb{L}B)$. In the second half of this section we produce a somewhat similar argument for the case when $B$ is $C_2-$linear.

\begin{proposition}\label{homfc}
Let $A$ be a $C_2-$motivic spectrum and suppose that $A\in Spt^{C_2}_{fcell}$. Then $\mathbb{R}\underline{\Hom}(A,E)\in Spt^{C_2}_{E,fcell}$.
\end{proposition}

\begin{proof}
Firstly, $\mathbb{R}\underline{\Hom}(S^{V,W},E)\simeq S^{-V,-W}\wedge E$ for any $V,W\in RO(C_2)$. It follows that every $\mathbb{R}\underline{\Hom}(S^{V,W},E)$ is finitely $E$-$C_2-$cellular. Since $\mathbb{R}\underline{\Hom}(-,E)$ preserves distinguished triangles and weak equivalences, $\mathbb{R}\underline{\Hom}(A,E)$ is finitely $E$-$C_2-$cellular. 
\end{proof}

\begin{remark}\label{inthommultmap}
For any $C_2-$motivic spectra $A$ and $B$, there is a natural map
\begin{align*}
\phi\colon\underline{\Hom}(A,E)\wedge \underline{\Hom}(B,E) 
&\to \underline{\Hom}(B,\underline{\Hom}(A,E)\wedge E) \\
&\to \underline{\Hom}(B,\underline{\Hom}(A,E\wedge E)) \\
&\xrightarrow{\sim} \underline{\Hom}(A\wedge B,E\wedge E) \\
&\to \underline{\Hom}(A\wedge B,E),
\end{align*}
where the first two arrows are applications of \cite[Remark 1.4.43.16 (3)]{stacks}, the third is \cite[Equation 1.27]{kelly}, and the last is the ring multiplication of $E$. In particular, using the identification $\underline{\Hom}(S^0,E)\cong E$, one finds that $\underline{\Hom}(X,E)$ is a bimodule over the ring spectrum $E$. Since $A\wedge S^0\to A$ is the identity, and since the ring multiplication of $E$ is associative, the above map factors as
\[
\underline{\Hom}(A,E)\wedge \underline{\Hom}(B,E)\to \underline{\Hom}(A,E)\wedge_E \underline{\Hom}(B,E)\xrightarrow{\eta_{A,B}} \underline{\Hom}(A\wedge B,E).
\]
These maps descend to the case where we use the derived monoidal functors:
\begin{align*}
\phi^\prime\colon\mathbb{R}\underline{\Hom}(A,E)\wedge^\mathbb{L} \mathbb{R}\underline{\Hom}(B,E)
&= Q\mathbb{R}\underline{\Hom}(A,E)\wedge Q\mathbb{R}\underline{\Hom}(B,E) \\
&\xrightarrow{q\wedge q} \mathbb{R}\underline{\Hom}(A,E)\wedge \mathbb{R}\underline{\Hom}(B,E) \\
&= \underline{\Hom}(QA,E)\wedge \underline{\Hom}(QB,E) \\
&\xrightarrow{\phi} \underline{\Hom}(QA\wedge QB,E) \\
&= \mathbb{R}\underline{\Hom}(A\wedge^\mathbb{L} B,E),
\end{align*}
which factors through $\mathbb{R}\underline{\Hom}(A,E)\wedge^\mathbb{L}_E \mathbb{R}\underline{\Hom}(B,E)$ for the same reasons. We also denote the derived factorisation by $\eta_{A,B}$.
\end{remark}

\begin{proposition}\label{bredmotez}
Let $A$ and $B$ be $C_2-$motivic spectra. If $A$ (or $B$) is a finite $C_2-$cell complex, then the derived map $\eta_{A,B}$ induces isomorphisms on all $\pi_{V,W}(-)$.
\end{proposition}

\begin{proof}
Fix $B$, and consider the class $\mathcal{A}$ of objects $A$ such that $\eta_{A,B}$ induces isomorphisms on tetra-graded homotopy groups. Using the compatible triangulation and closed monoidal structure of $SH^{C_2}$ we conclude that derived monoidal functors preserve weak equivalences and homotopy cofibre sequences. It follows (using the five lemma) that $\mathcal{A}$ is closed under weak equivalences and possesses two-out-of-three for homotopy cofibre sequences. As all spheres are strongly dualisable, there are stable weak equivalences $\mathbb{R}\underline{\Hom}(S^{V,W},E)\simeq S^{-V,-W}\wedge^\mathbb{L}E$ in $Spt^{C_2}$. Using standard adjunctions,
\begin{align*}
\pi_\bullet(\mathbb{R}\underline{\Hom}(S^{V,W},E)\wedge^\mathbb{L}_E\mathbb{R}\underline{\Hom}(B,E))
&\cong \pi_\bullet(S^{-V,-W}\wedge^\mathbb{L}E\wedge^\mathbb{L}_\mathbb{E}\mathbb{R}\underline{\Hom}(B,E)) \\
&\cong \pi_\bullet(\mathbb{R}\underline{\Hom}(S^{V,W},\mathbb{R}\underline{\Hom}(B,E))) \\
&\cong \pi_\bullet(\mathbb{R}\underline{\Hom}(S^{V,W}\wedge^\mathbb{L}B,E)),
\end{align*}
and the class contains all spheres. Hence, it contains all finite $C_2-$cell complexes.
\end{proof}

\begin{theorem}\label{cellkunn}
Suppose that $A$ and $B$ are two $C_2-$motivic spectra and that $A$ is finitely $C_2-$cellular. Let $E$ be a fibrant-cofibrant $C_2-$motivic ring spectrum. Then there exists a strongly convergent penta-graded K\"unneth spectral sequence of the form
\[
E^2_{\alpha,(-V,-W)}=\left[\tor_\alpha^{E^\bullet}(E^\bullet A,E^\bullet B)\right]^{(V,W)}
\Rightarrow E^{V-\alpha,W}(A\wedge^\mathbb{L}B).
\]
\end{theorem}

\begin{proof}
By Proposition \ref{homfc}, we may apply \autoref{htpyss} at the derived internal mapping spaces $M=\mathbb{R}\underline{\Hom}(A,E)$ and $N=\mathbb{R}\underline{\Hom}(B,E)$ to obtain the spectral sequence
\begin{align*}
E^2_{\alpha,(-V,-W)}
&=\tor^{E_\bullet}_{\alpha,(-V,-W)}(\mathbb{R}\underline{\Hom}(A,E)_\bullet,\mathbb{R}\underline{\Hom}(B,E)_\bullet) \\
&\Rightarrow (\mathbb{R}\underline{\Hom}(A,E)\wedge^\mathbb{L}_E\mathbb{R}\underline{\Hom}(B,E))_{(\alpha-V,-W)}.
\end{align*}
By Proposition \ref{bredmotez}, this is
\[
E^2_{\alpha,(-V,-W)}=\left[\tor^{E^\bullet}_\alpha(E^\bullet A,E^\bullet B)\right]^{(V,W)}
\Rightarrow E^{V-\alpha,W}(A\wedge^\mathbb{L}B).
\]
\end{proof}

We wish to show that the K\"unneth spectral sequence also converges when one factor is $C_2-$linear. In this case, we rely on the machinery of cellular approximation and the generalised Thom isomorphism. We begin by developing the former, which follows closely the proofs in \cite[Proposition 7.3, Lemma 7.6]{dugger}.

\begin{proposition}\label{cellapproxobj}
For any $E$-module $X$, there is a zig-zag
\[
\cell_E(X)\to \hat{X} \leftarrow X
\]
of $E$-module maps in which $X\to\hat{X}$ is a weak equivalence, $\cell_E(X)\to\hat{X}$ induces isomorphisms on tetra-graded homotopy groups, and $\cell_E(X)$ is $E$-$C_2-$cellular.
\end{proposition}

\begin{proof} 
Let $X\to \hat{X}$ be a fibrant replacement (in the $E$-module model structure). Consider all maps $f\colon S^{V,W}\wedge E\to \hat{X}$ as $V$ and $W$ range over $RO(C_2)$, and let $C_0$ denote the wedge sum $\bigvee_f S^{V,W}\wedge E$. There is a canonical map $C_0\to\hat{X}$. Factor this map as $C_0 \tilde{\rightarrowtail} \hat{C}_0 \to\hat{X}$, where the first map is a trivial cofibration and the second is a fibration. Next, consider all maps $f\colon S^{V,W}\wedge E\to \hat{C}_0$ which become zero in $\pi_{V,W}(\hat{X})$. We get a map $\bigvee_fS^{V,W}\wedge E\to\hat{C}_0$, and let $C_1$ be the homotopy cofibre. There exists a commutative triangle of the form:
\[
\begin{tikzcd}
\hat{C}_0 \ar[d] \ar[r] & \hat{X} \\
C_1. \ar[ur]
\end{tikzcd}
\]
We again factor $C_1\to \hat{X}$ as $C_1 \tilde{\rightarrowtail} \hat{C}_1\to \hat{X}$, and repeat the procedure to get $C_2$. Continuing, we get a sequence of fibrant objects 
\[
\hat{C}_0\to \hat{C}_1\to \hat{C}_2\to \cdots
\]
all with maps to $\hat{X}$. We define $\cell_E(X)$ to be the homotopy colimit $\hocolim \hat{C}_n$ and note that there is a natural map $\cell_E(X)\to\hat{X}$. This map is surjective on homotopy groups by construction. Injectivity follows from the isomorphisms $\pi_{V,W}\cell_E(X) \cong \colim_n\pi_{V,W}\hat{C}_n$ (Remark \ref{htpyfcl}). Finally, since each $\hat{C}_i$ is $E$-$C_2-$cellular, $\cell_E(X)$ is too.
\end{proof}

\begin{corollary}\label{cellapprox}
The category of $E$-modules is equipped with functorial $E$-$C_2-$cellular approximation, denoted $\cell_E$.
\end{corollary}

\begin{lemma}\label{cellhocofib}
The functor $\cell_E$ preserves homotopy cofibre sequences.
\end{lemma}

\begin{proof}
Similar to \cite[Lemma 7.6]{dugger}.
\end{proof}

The following is \cite[Definition 3.19]{hvo2}.

\begin{definition}\label{typevthomiso} Let $E$ be a $C_2-$motivic commutative ring spectrum and let $\xi\colon Y\to X$ be a $C_2-$equivariant vector bundle in $Sm^{C_2}_k$. An $E$-Thom class for $\xi$ is a class $u\in E^{\star,\star}_{C_2}(\Th\xi)$ with the property that, for any morphism $f\colon Z\to X$ in $Sm^{C_2}_k$, the composition
\[
E^{\star,\star}_{C_2}(Z_+)\xrightarrow{1\otimes f^\ast u} E^{\star,\star}_{C_2}(Z_+)\otimes E^{\star,\star}_{C_2}(\Th f^\ast\xi) \xrightarrow{\Delta^\ast} E^{\star,\star}_{C_2}(\Th f^\ast\xi)
\]
is an isomorphism. Here, $\Delta\colon \Th f^\ast\xi\to Z_+\wedge \Th f^\ast\xi$ is the Thom diagonal. We say that a $C_2-$motivic commutative ring spectrum satisfies {\it{equivariant Thom isomorphism}} if, for every $C_2-$representation $V$ and every {\it{equivariant algebraic vector bundle of type $V$}}, there is an associated Thom class in degree $(2V,V)$.
\end{definition}

\begin{remark}
Let $E$ be a $C_2-$motivic ring spectrum satisfying equivariant Thom isomorphism, $\xi$ an equivariant vector bundle over a smooth $C_2-$scheme $X$, and $Y$ a $C_2-$motivic spectrum. If $\Delta$ is the Thom diagonal $\Th\xi\to \Th\xi\wedge X_+$, and $1_Y$ is the identity on $Y$, we write $\alpha$ for the induced morphism $\underline{\Hom}(\Sigma^\infty\Delta\wedge 1_Y,E)$. For a homotopy class $S^{-V,-W}\to \underline{\Hom}(\Sigma^\infty\Th\xi,E)$, we have the composite
\begin{align*}
S^{-V,-W}\wedge\underline{\Hom}(\Sigma^\infty X_+\wedge Y,E)
&\to \underline{\Hom}(\Sigma^\infty\Th\xi,E)\wedge\underline{\Hom}(\Sigma^\infty X_+\wedge Y,E) \\
&\xrightarrow{\phi} \underline{\Hom}(\Sigma^\infty(\Th\xi\wedge X_+)\wedge Y,E) \\
&\xrightarrow{\alpha} \underline{\Hom}(\Sigma^\infty\Th\xi\wedge Y,E),
\end{align*}
where $\phi$ is as in Remark \ref{inthommultmap}. Write $\eta_Y$ for the derived adjoint map
\[
\mathbb{R}\underline{\Hom}(\Sigma^\infty X_+\wedge^\mathbb{L}Y,E)
\to S^{V,W}\wedge^\mathbb{L} \mathbb{R}\underline{\Hom}(\Sigma^\infty\Th\xi\wedge^\mathbb{L}Y,E).
\]
\end{remark}

\begin{proposition}[Generalised Thom isomorphism]\label{genthom}
Let $E$ be a $C_2-$motivic ring spectrum satisfying equivariant Thom isomorphism and let $\xi$ be an equivariant vector bundle of type $V$ over a smooth $C_2-$scheme $X$. Then, for every $C_2-$motivic spectrum $Y$, the map
\[
\eta_Y\colon \mathbb{R}\underline{\Hom}(\Sigma^\infty X_+\wedge^\mathbb{L}Y,E)
\to S^{2V,V}\wedge^\mathbb{L} \mathbb{R}\underline{\Hom}(\Sigma^\infty \Th\xi\wedge^\mathbb{L}Y,E)
\]
induces isomorphisms on $\pi_\bullet$.
\end{proposition}

\begin{proof}
Fix $X$ and $\xi$. Let $\mathcal{T}$ be the full subcategory of $SH^{C_2}$ consisting of all $C_2-$motivic spectra $Y$ such that $\eta_Y$ induces isomorphisms on homotopy groups. The class contains $\Sigma^\infty Z_+$ for every smooth $C_2-$scheme $Z$, as this is the equivariant Thom isomorphism for the bundle $\pi^\ast\xi$, where $\pi\colon X\times Z\to X$ is the projection. Adjunction and the duality of spheres give the commutative diagram
\[
\begin{tikzcd}
\pi_\bullet\mathbb{R}\underline{\Hom}(\Sigma^\infty X_+\wedge^\mathbb{L}Y\wedge^\mathbb{L}S^{W,W^\prime},E) \ar[d,"\cong"'] \ar[r]
& \pi_\bullet(S^{2V,V}\wedge^\mathbb{L}\mathbb{R}\underline{\Hom}(\Sigma^\infty\Th\xi\wedge^\mathbb{L}Y\wedge^\mathbb{L}S^{W,W^\prime},E))
\ar[d,"\cong"] \\
\pi_{\bullet+W,W^\prime}\mathbb{R}\underline{\Hom}(\Sigma^\infty X_+\wedge^\mathbb{L}Y,E) \ar[r]
& \pi_{\bullet+W,W^\prime}(S^{2V,V}\wedge^\mathbb{L}\mathbb{R}\underline{\Hom}(\Sigma^\infty\Th\xi\wedge^\mathbb{L}Y,E))
\end{tikzcd}
\]
in which the top horizontal arrow $\eta_{Y\wedge^\mathbb{L}S^{W,W^\prime}}$ is an isomorphism if and only if the bottom one $\eta_Y$ is. Ergo, the class is closed under $(W,W^\prime)$-suspension for each $W,W^\prime\in RO(C_2)$. In particular, $\mathcal{T}$ is closed under the triangulated shift and it contains
\[
\mathcal{G}=\{T^{-1}\wedge^\mathbb{L}\Sigma^\infty X_+:X\in Sm^{C_2}_k, \text{ } T\in Sph_k\}.
\] 
As $\mathbb{R}\underline{\Hom}(-,E)$ and $-\wedge^\mathbb{L}E$ preserve distinguished triangles (up to sign), $\mathcal{T}$ is triangulated. The distributivity of smash over wedge and the preservation of coproducts by $\mathbb{R}\underline{\Hom}(-,E)$ and $-\wedge^\mathbb{L}E$ ensure that $\mathcal{T}$ is closed under coproducts. We conclude from Proposition \ref{shcompgen} that $\mathcal{T}$ is the entire category $SH^{C_2}$.
\end{proof}

\begin{proposition}\label{bredmotlinez}
Let $E$ be a $C_2-$motivic ring spectrum satisfying equivariant Thom isomorphism. Let $X,Y\in Spt^{C_2}$ and suppose that $X$ is $C_2-$linear. The composite homotopy class
\begin{align*}
\phi_X\colon \cell_E(\mathbb{R}\underline{\Hom}(X,E))\wedge^\mathbb{L}_E \mathbb{R}\underline{\Hom}(Y,E)
&\to \mathbb{R}\underline{\Hom}(X,E)\wedge^\mathbb{L}_E\mathbb{R}\underline{\Hom}(Y,E) \\
&\to \mathbb{R}\underline{\Hom}(X\wedge^\mathbb{L}Y,E)
\end{align*}
induces an isomorphism on $\pi_\bullet$.
\end{proposition}

\begin{proof}
Let $\mathcal{C}$ denote the class of all $C_2-$motivic spectra $A$ such that for all $C_2-$motivic spectra $Y$, the composite $\phi_A$ induces isomorphisms on tetra-graded homotopy groups. We want to prove that $\mathcal{C}$ contains all $C_2-$linear spectra. The class is closed under weak equivalences (since the monoidal functors are derived) and contains the spheres $S^{V,W}$ by the duality of spheres. Since $\mathbb{R}\underline{\Hom}(-,E)$, $\wedge^\mathbb{L}_E$, and $\cell_E$ (Lemma \ref{cellhocofib}) preserve homotopy cofibre sequences, applying the five lemma shows that the class has the two-out-of-three property for homotopy cofibre sequences. It remains to show that if $\xi$ is an equivariant vector bundle of type $V$ over a smooth $C_2-$scheme $X$, then $\Sigma^\infty\Th\xi$ belongs to $\mathcal{C}$ if and only if $\Sigma^\infty X_+$ does. Applying Thom isomorphism (Definition \ref{typevthomiso}) at the level of $C_2-$spectra, we have a map 
\[
u\colon \mathbb{R}\underline{\Hom}(\Sigma^\infty X_+,E)\to S^{2V,V}\wedge^\mathbb{L}\mathbb{R}\underline{\Hom}(\Sigma^\infty\Th\xi,E)
\]
that induces an isomorphism on $\pi_\bullet$. Corollary \ref{pidetectswe} implies that $\cell_E(\mathbb{R}\underline{\Hom}(\Sigma^\infty X_+,E))$ is weakly equivalent to $S^{2V,V}\wedge^\mathbb{L} \cell_E(\mathbb{R}\underline{\Hom}(\Sigma^\infty\Th\xi,E))$. We look to the commutative diagram
\[
\begin{tikzcd}
\cell_E(\mathbb{R}\underline{\Hom}(\Sigma^\infty X_+,E))\wedge^\mathbb{L}_E\mathbb{R}\underline{\Hom}(Y,E) \ar[d] \ar[r]
& \mathbb{R}\underline{\Hom}(\Sigma^\infty X_+\wedge^\mathbb{L}Y,E) \ar[d,"\eta_Y"] \\
S^{2V,V}\wedge^\mathbb{L}\cell_E(\mathbb{R}\underline{\Hom}(\Sigma^\infty\Th\xi,E))\wedge^\mathbb{L}_E\mathbb{R}\underline{\Hom}(Y,E) \ar[r]
&S^{2V,V}\wedge^\mathbb{L} \mathbb{R}\underline{\Hom}(\Sigma^\infty\Th\xi\wedge^\mathbb{L} Y,E)
\end{tikzcd}
\]
in which (using Proposition \ref{genthom}) the vertical maps induce isomorphism on homotopy groups. It follows that the top horizontal map induces an isomorphism on $\pi_\bullet$ if and only if the bottom map does. This is equivalent to property $4$ of $C_2-$linear spectra. Therefore $\phi_X$ induces isomorphisms on homotopy groups for all $C_2-$linear $X$.
\end{proof}

Combining \autoref{htpyss} and Proposition \ref{bredmotlinez} gives our second K\"unnneth theorem. This proof  is almost similar with \cite[Theorem 8.12]{dugger} which in turn is similar to \cite{joshua01}.

\begin{theorem}\label{linkunss}
Suppose $E$ is a $C_2-$motivic ring spectrum satisfying equivariant Thom isomorphism for equivariant algebraic bundles of type $V$. If $X$ and $Y$ are $C_2-$motivic spectra such that $X$ is $C_2-$linear, then there is a strongly convergent K\"unneth spectral sequence as in \autoref{cellkunn}.
\end{theorem}

\begin{proof}
We may assume $E$ is a fibrant-cofibrant $C_2-$motivic ring spectrum. By Proposition \ref{bredmotlinez}, for every $C_2-$linear $C_2-$motivic spectrum $X$ and every $C_2-$motivic spectrum $Y$, the map
\[
\pi_{V,W}(\cell_E(\mathbb{R}\underline{\Hom}(X,E))\wedge^\mathbb{L}_E \mathbb{R}\underline{\Hom}(Y,E))
\to \pi_{V,W}\mathbb{R}\underline{\Hom}(X\wedge^\mathbb{L}Y,E)
\]
is an isomorphism for each pair $(V,W)\in RO(C_2)^2$. Applying \autoref{htpyss} with $M=\cell_E(\mathbb{R}\underline{\Hom}(X,E))$ and $N=\mathbb{R}\underline{\Hom}(Y,E)$, there is a strongly convergent spectral sequence of the form
\[
\tor^{E^\bullet}_{\alpha,(-V,-W)}(\pi_\bullet\cell_E(\mathbb{R}\underline{\Hom}(X,E)),E^\bullet Y)
\Rightarrow E^{V-\alpha,W}(X\wedge^\mathbb{L}Y).
\]
But $\cell_E(\mathbb{R}\underline{\Hom}(X,E))\to \mathbb{R}\underline{\Hom}(X,E)$ induces an isomorphism on tetra-graded homotopy groups, so we are done.
\end{proof}

\begin{remark}\label{kuncollapse}
Let $E=\textbf{M}\underline{A}^\prime$ be a fibrant-cofibrant replacement for the $C_2-$Bredon motivic cohomology spectrum with coefficients in the commutative ring $A$ \cite[Definition 3.2]{hvo2}. In this case, $E^\bullet(-)\cong\widetilde{H}^{\star,\star}_{C_2}(-)$ computes reduced $C_2-$Bredon motivic cohomology and $E^\bullet\cong H^{\star,\star}_{C_2}(k)$ \cite[Definition 3.3]{hvo2}. Let $X$ and $Y$ be $C_2-$motivic spectra, and suppose that $Y$ is $C_2-$linear. As Bredon motivic cohomology satisfies Thom isomorphism for equivariant algebraic bundles of type $V$ \cite[Theorem 3.26]{hvo2}, we may apply \autoref{linkunss} to obtain a strongly convergent spectral sequence
\[
E^2_{\alpha,(-V,-W)}=
\left[\tor_\alpha^{H_{C_2}^{\star,\star}(k)}(\widetilde{H}_{C_2}^{\star,\star}(X),\widetilde{H}_{C_2}^{\star,\star}(Y))\right]^{V,W}
\Rightarrow \widetilde{H}_{C_2}^{V-\alpha,W}(X\wedge^\mathbb{L} Y).
\]
If, moreover, $\widetilde{H}^{\star,\star}_{C_2}(Y)$ is a free $H_{C_2}^{\star,\star}(k)$-module, then
\[
E^\infty_{\alpha,(-V,-W)}=E^2_{\alpha,(-V,-W)}=
\begin{cases}
\left(\widetilde{H}_{C_2}^{\star,\star}(X)\otimes_{H_{C_2}^{\star,\star}(k)}\widetilde{H}_{C_2}^{\star,\star}(Y)\right)^{V,W}
& \alpha=0\\
0 & \alpha\neq 0.
\end{cases}
\]
Consequently, in the filtration $F_\ast \widetilde{H}_{C_2}^{V-\ast,W}(X\wedge Y)$,
\[
\frac{F_\alpha\widetilde{H}_{C_2}^{V-\alpha,W}(X\wedge Y)}{F_{\alpha-1}\widetilde{H}_{C_2}^{V-\alpha,W}(X\wedge Y)} \cong
\begin{cases}
\left(\widetilde{H}_{C_2}^{\star,\star}(X)\otimes_{H^{\star,\star}_{C_2}(k)}\widetilde{H}_{C_2}^{\star,\star}(Y)\right)^{V,W}
& \alpha=0\\
0 & \alpha\neq 0.
\end{cases}
\]
This produces the K\"unneth formula
\begin{align*}
\widetilde{H}_{C_2}^{\star,\star}(X\wedge Y) &\cong
\widetilde{H}_{C_2}^{\star,\star}(X)\otimes_{H_{C_2}^{\star,\star}(k)}\widetilde{H}_{C_2}^{\star,\star}(Y). 
\end{align*}
\end{remark}

\begin{example}
Let $X$ be a motivic $C_2-$space. By Example \ref{elementarycell} viii, $\mathbb{P}(\sigma+1)$ is finitely $C_2-$cellular. Applying Theorem \ref{cellkunn}, there is a convergent K\"unneth spectral sequence for $X\times\mathbb{P}(\sigma+1)$. Using the identification $(\mathbb{P}(\sigma+1),\ast)\simeq S^{2\sigma,\sigma}$ \cite[Equation 27]{hko1}, we may compute the cohomology of the unpointed projective line as
\[
H_{C_2}^{\star,\star}(\mathbb{P}(\sigma+1))=H_{C_2}^{\star,\star}(k)\oplus \Sigma^{2\sigma,\sigma}H_{C_2}^{\star,\star}(k),
\]
which is free over $H_{C_2}^{\star,\star}(k)$. Remark \ref{kuncollapse} ensures that the spectral sequence collapses. Ergo, there is a  K\"unneth isomorphism
\[H_{C_2}^{\star,\star}(X\times\mathbb{P}(\sigma+1))
\cong H_{C_2}^{\star,\star}(X)\otimes_{H_{C_2}^{\star,\star}(k)}H_{C_2}^{\star,\star}(\mathbb{P}(\sigma+1)).\]
In particular
\[H^{3,1}_{C_2}(X\times \mathbb{P}(\sigma+1))=H^{3,1}_{C_2}(X)\oplus H^{3-2\sigma,1-\sigma}_{C_2}(X).\]
\end{example}

\bibliographystyle{plain}
 \bibliography{cellpaperbib}
 \vspace{10pt}
	\noindent
        Joshua Ham\\
	UNSW Sydney\\
	Department of Mathematics and Statistics\\
	NSW 2052 Australia\\
	\texttt{joshua.ham@unswalumni.com}
	
\vspace{10pt}
	\noindent
	Mircea Voineagu\\
	UNSW Sydney\\
	Department of Mathematics and Statistics\\
	NSW 2052 Australia\\
	\texttt{m.voineagu@unsw.edu.au}

\end{document}